\documentclass[11pt,reqno]{amsart}
\usepackage[colorlinks=true,allcolors=blue]{hyperref}
\usepackage{color}
\usepackage{amsmath, amssymb, amsthm}

\usepackage{mathrsfs}
\usepackage{mathtools}
\usepackage{fullpage}
\usepackage[noadjust]{cite}
\usepackage{graphics}
\usepackage{pifont}
\usepackage{tikz}
\usepackage{tikz-cd}
\usepackage{bbm}
\usepackage[T1]{fontenc}

\usetikzlibrary{arrows.meta}

\usepackage{environ}
\usepackage{framed}
\usepackage{url}
\usepackage[linesnumbered,ruled,vlined]{algorithm2e}
\usepackage[noend]{algpseudocode}
\usepackage[labelfont=bf]{caption}
\usepackage{cite}
\usepackage{framed}
\usepackage[framemethod=tikz]{mdframed}
\usepackage{appendix}
\usepackage{graphicx}
\usepackage[textsize=tiny]{todonotes}
\usepackage{tcolorbox}
\usepackage{enumerate}
\usepackage[shortlabels]{enumitem}
\allowdisplaybreaks[1]

\apptocmd{\sloppy}{\hbadness 10000\relax}{}{} 

\usepackage[final]{showkeys} 

\colorlet{refkey}{orange!20}
\colorlet{labelkey}{blue!30}

\numberwithin{equation}{section}
\newtheorem{theorem}{Theorem}[section]
\newtheorem{proposition}[theorem]{Proposition}
\newtheorem{lemma}[theorem]{Lemma}

\newtheorem*{sym-lem-rpt}{Lemma \ref{lem:symmetrization}}

\newtheorem{corollary}[theorem]{Corollary}

\newtheorem*{question*}{Question}

\theoremstyle{definition}
\newtheorem{definition}[theorem]{Definition}
\newtheorem{problem}[theorem]{Problem}

\newtheorem*{definition*}{Definition}

\theoremstyle{remark}
\newtheorem*{remark}{Remark}
\newtheorem*{remarks}{Remarks}

\newcounter{step}
\newcommand{\proofstep}{%
  \refstepcounter{step}%
  \par\medskip\noindent
  \textbf{Step \thestep.}
}

\newcommand{\eps}{\varepsilon}

\renewcommand{\le}{\leqslant}
\renewcommand{\ge}{\geqslant}
\renewcommand{\leq}{\leqslant}
\renewcommand{\geq}{\geqslant}

\newcommand\Z{\mathbf{Z}}

\newcommand\C{\mathbf{C}}
\newcommand\R{\mathbf{R}}
\newcommand\N{\mathbf{N}}
\newcommand\F{\mathbf{F}}
\renewcommand\P{\mathbf{P}}
\newcommand\E{\mathbf{E}}
\newcommand{\ent}[1]{\mathbf{H}[#1]}
\newcommand{\cob}[1]{\mathrm{d}^{#1}}

\DeclareMathOperator{\rk}{rank}

\DeclareMathOperator{\Mat}{Mat}
\DeclareMathOperator{\Sym}{Sym}

\DeclareMathOperator{\codim}{codim}

\DeclareMathOperator{\spn}{span}
\newcommand\im{\operatorname{im}}
\newcommand\arank{\operatorname{arank}}
\newcommand\prank{\operatorname{prank}}

\newcommand{\Spn}[2]{\operatorname{Span}(#1:#2)}

\allowdisplaybreaks

\newcommand{\md}[1]{\ensuremath{\,(\textup{mod}\, #1)}}

\newcommand{\dist}[2]{{\operatorname{d}[#1;#2]}}

\def\H{\mathbf{H}}
\def\I{\mathbf{I}}

\title{A polynomial inverse theorem for the $U^4(\F_p^n)$-norm}
\author{Ben Green}
\address{Mathematical Institute, Andrew Wiles Building, Radcliffe Observatory Quarter, Woodstock Rd, Oxford OX2 6QW, UK}
\email{ben.green@maths.ox.ac.uk}

\author{Sarah Peluse}
\address{Department of Mathematics, Stanford University, 450 Jane Stanford Way, Building 380, Stanford, CA 94305, USA}
\email{speluse@stanford.edu}

\begin{document}

\begin{abstract}
  We prove an inverse theorem with polynomial bounds for the Gowers $U^4$-norm in finite-dimensional vector spaces over finite fields. Let $f : \F_p^n \rightarrow \C$ be a $1$-bounded function with $\Vert f \Vert_{U^4(\F_p^n)} \ge \delta$, where $\delta \in (0, \frac{1}{2})$. Then there is some polynomial $P : \F_p^n \rightarrow \R/\Z$ of degree at most $3$ such that $|\E_{x \in \F_p^n} f(x) e(P(x))| \gg \delta^C$, where $C$ depends only on $p$.
\end{abstract}

\thanks{SP was partially supported by NSF grant DMS-2516641, a
Sloan Research Fellowship, and a Packard Fellowship.}

\maketitle
\setcounter{tocdepth}{1}
\tableofcontents

\section*{AI declaration}
The initial proof was generated by ChatGPT-6.2 Astra upon prompting to look
for a proof of the inverse theorem for the $U^4(\F_p^n)$-norm using
entropy methods such as those used in the state-of-the-art arguments
for the $U^3(\F_p^n)$-norm. The argument was then comprehensively
reorganised and rewritten by the authors, with further AI
assistance. This manuscript is fully human-written.

\section{Introduction}\label{sec:intro}

Let $p$ be a fixed prime and $n \in \N$ an integer. Our main concern in this paper is with the Gowers $U^4$-norm
\[ \|f\|_{U^4(\F_p^n)} \coloneqq \left( \E_{x,h_1,h_2,h_3, h_4\in
      \F_p^n} \Delta_{h_1, h_2,h_3, h_4} f(x) \right)^{1/16},\] where
$\Delta_h f(x) \coloneqq f(x) \overline{f(x+h)}$,
$\Delta_{h_1,h_2,h_3,h_4} \coloneqq \Delta_{h_1} \cdots \Delta_{h_4}$, and we
use the averaging notation
$\E_{x \in A} \coloneqq \tfrac{1}{|A|} \sum_{x \in A}$. For background
on this norm, which was originally introduced in the setting of cyclic
groups by Gowers~\cite{Gowers1998,Gowers2001} in the course of his
proof of the first reasonable bounds in Szemer\'edi's theorem, see
\cite{Milicevic2026}. 

A map $P : \F_p^n \rightarrow \R/\Z$ is said to be \emph{polynomial of degree at most $3$} if $\partial_{h_1}\partial_{h_2}\partial_{h_3}\partial_{h_4} P(x) = 0$ for all $x, h_1, h_2, h_3, h_4 \in \F_p^n$ where, for a function $\phi$ between abelian groups, $\partial_h \phi(x) := \phi(x) - \phi(x + h)$. We will not explicitly indicate dependence of implied constants on $p$, though they can all be taken to be fixed polynomials in $p$. Write
$e(x) := e^{2\pi i x}$ and $e_p(x) := e^{2\pi i x/p}$.

Our main result is an inverse theorem for the $U^4$-norm with polynomial bounds.

\begin{theorem}\label{thm:main}
  Let $\delta \in (0,\frac{1}{2})$. Let $f:\F_p^n\to\mathbf{C}$ be $1$-bounded with $\|f\|_{U^4}\geq\delta$. Then, there exists a polynomial
  $P:\F_p^n\to\R/\Z$ of degree at most three such that $|\mathbf{E}_{x\in \F_p^n}f(x)e(P(x))|\gg \delta^{O(1)}$. 
\end{theorem}
\begin{remark} It can be shown (directly from Theorem \ref{thm:main}) that if desired we may require $P$ to take values in $\frac{1}{m}\Z/\Z$, where $m = p$ for $p \ge 3$ and $m = 4$ when $p = 2$. This follows using \cite[Lemma 1.7]{TaoZiegler2012}, which implies that (after translating so that $P(0) = 0$) $m P(x) = \frac{1}{p}L(x)$ for some linear $L$. Fourier arguments as in the proof of \cite[Theorem 1.1]{BSST} may then be used to eliminate $L$, at a cost in the implied constant in the $\gg$ notation. When $p = 2$, it is known \cite{gt-u4-counterexample,LMS} that we cannot take $P$ to have values in $\frac{1}{2}\Z/\Z$.
\end{remark}

A theorem of this type for the $U^2$-norm (with $\deg P = 1$) is very
straightforward, and the corresponding theorem for the $U^3$-norm was
obtained fairly recently by Gowers, Manners, Tao and the first author
\cite{GGMT-f2,GGMT-fp}. This will be an ingredient in our arguments and we
state it formally in Theorem \ref{thm:U3} below. Previously, the best
known lower bound in Theorem~\ref{thm:main} was quasipolynomial, a result of Mili\'cevi\'c~\cite{Milicevic2024}, who has also very recently
proven quasipolynomial bounds in the inverse theorems for the
$U^s$-norms for all $s\geq 5$ in the high-characteristic setting as
well~\cite{Milicevic2026}. The first ever inverse theorems for the $U^s$-norms in finite-dimensional vector spaces over finite fields were proven by Tao and the first author~\cite{GreenTao2008II} ($p\geq 3$) and Samorodnitsky~\cite{Samorodnitsky2007} ($p=2$) for the $U^3$-norm and by Bergelson, Tao, and Ziegler~\cite{BergelsonTaoZiegler2010,TaoZiegler2010} for general $U^s$-norms in the high-characteristic case; the assumption on characteristic was removed in \cite{TaoZiegler2012}. 

We will prove Theorem \ref{thm:main} via a standard sequence of
reductions from the following proposition. Denote by $\Mat_n(\F_p)$ the space of all $n \times n$ matrices over $\F_p$ and by $\Sym_n(\F_p)$
the subspace of symmetric $n \times n$ matrices over $\F_p$. For any function
$M : \F_p^n \rightarrow \Mat_n(\F_p)$, we define the first coboundary by
\[ (\cob{1}M)(x, y) := M(x) + M(y) - M(x + y).\]
Note that $\cob{1}M \equiv 0$ if and only if $M$ is linear.

\begin{proposition}\label{rank-cohomo}
  Let $r \in \N$ and $\delta \in (0,1]$. Let $A \subseteq \F_p^n$ be a symmetric set\footnote{that is, if $x \in A$ then $-x \in A$}, and let $M: A \to \Sym_n(\F_p)$. Suppose that there are
  at least $\delta p^{2n}$ pairs $(x, y) \in \F_p^n \times \F_p^n$ with
  $x, y, x + y \in A$ and $\rk((\cob{1} M)(x,y)) \le r$.
  Then there is an affine-linear map $\tilde M : \F_p^n \rightarrow \Mat_n(\F_p)$ and a subset $A' \subseteq A$ with $|A'| \ge \delta^{O(1)} p^{n - O(r)}$ such that $\rk (M(x) - \tilde M(x)) \ll r + \log(2/\delta)$ for all $x \in A'$.
\end{proposition}
\begin{remarks}
Taking transposes, since $M$ is symmetric we also have $\rk(M(x) - \tilde M(x)^T) \ll r + \log(2/\delta)$. If $p \ne 2$, by considering $\frac{1}{2}(\tilde M + \tilde M^T)$, one may in fact assume that $\tilde M$ in the conclusion of Proposition \ref{rank-cohomo} takes values in $\Sym_n(\mathbf{F}_p)$. A more elaborate argument using Theorem \ref{thm:rank} gives the same conclusion when $p = 2$. We will not need $\tilde{M}$ to take values in $\Sym_n(\mathbf{F}_p)$ for the application to Theorem~\ref{thm:main}, however.

If one wanted an analogous result for maps $M : A \rightarrow \Mat_n(\F_p)$, this could be deduced from the above via the embedding $\Mat_n(\F_p) \rightarrow \Sym_{2n}(\F_p)$ given by $B \mapsto \left(\begin{smallmatrix} 0 & B \\ B^T & 0 \end{smallmatrix}\right)$; we leave the details to the interested reader.
\end{remarks}

Statements related to the above have previously been studied
\cite{KazhdanZiegler2018,Milicevic2024,Peluse2026} both for their own
interest and in connection with the $U^4$-inverse theorem. In
particular, Kazhdan and Ziegler~\cite{KazhdanZiegler2018} showed that, when $p\geq 5$,
the inverse theorem for the $U^4$-norm implies the case $A=\F_p^n$ and $\delta=1$ of Proposition~\ref{rank-cohomo} (where in this case
they can take $A'=\F_p^n$), with their quantitative bound on
$\rk(M(x)-\tilde{M}(x))$ depending on the
quantitative bound in the $U^4$-inverse theorem. A minor modification
of their argument shows that polynomial bounds in the $U^4$-inverse
theorem in fact imply Proposition~\ref{rank-cohomo}, and so this
proposition and Theorem~\ref{thm:main} are quantitatively equivalent.

We will give the deduction of Theorem \ref{thm:main} from Proposition
\ref{rank-cohomo} in Section \ref{sec:standard}. The rest of the paper
is devoted to establishing Proposition \ref{rank-cohomo}, which is new
even in the case $\delta = 1$. We will give an overview of the
argument in Section \ref{overview-sec} below. Here, we remark on one
ingredient which seems new to us, and potentially of independent
interest.
\begin{proposition}\label{prop:subspaces}
  Let $r \ge 1$. Let $V, V'$ be independent random subspaces of
  $\F_p^n$ with $\dim V, \dim V' \le r$. Then there is a
  \textup{(}deterministic\textup{)} subspace $W$ such that $\dim W \ll r$ and $\P(V \cap V' \subseteq W) \ge  p^{-O(r)}$.
\end{proposition}
In fact, we will need a slight generalisation of this, stated and
proven in Proposition \ref{prop:subspaces-tech} below.

One key ingredient throughout the proof of Theorem~\ref{thm:main} will be the Polynomial Freiman-Ruzsa Conjecture (PFR) in $\F_p^n$, which was
obtained in \cite{GGMT-f2} (for $p = 2$) and \cite{GGMT-fp} (for odd
$p$). We will actually apply this result three times, in two slightly
different forms, which were known to be equivalent before either was
proven~\cite{GreenMannersTao2025}.

\begin{proposition}\label{PFR}
 Let $m,n \in \N$.  We have the following two statements.
\begin{enumerate}
\item[\textup{(1)}] Suppose that $A \subseteq \F_p^n$ and that
  $f : A \rightarrow \F_p^m$ is a map with the property that
  \begin{equation*}
      \P_{x, y \in \F_p^n } \big(x, y, x + y \in A, \, f(x ) + f(y) = f(x + y)\big)\ge \delta.
  \end{equation*}
  Then there is a set $A' \subseteq A$, $|A'| \ge \delta^{O(1)} p^n$,
  and an affine linear map $\tilde f : \F_p^n \rightarrow \F_p^m$ such
  that $f(x) = \tilde f(x)$ for $x \in A'$.
\item[\textup{(2)}] Suppose that $X, Y$ are $\F_p^n$-valued random variables. Then
  there is some subspace $H \le \F_p^n$ such that
  $\dist{X}{U_H} \ll \dist{X}{Y}$, where the distance is entropic
  Ruzsa distance and $U_H$ denotes the uniform random variable on $H$.
\end{enumerate}
\end{proposition}

For a fuller discussion of the concepts relevant to (2), see Appendix
\ref{ent-app}. One surprising feature is that Proposition \ref{PFR}
(2) will be the key input to the proof of Proposition
\ref{prop:subspaces}, which \emph{a priori} does not seem to involve
related concepts.

\subsection*{Acknowledgements and other work}

While we were preparing this paper we received a manuscript from
Mohammad Albinhassan, Frederik Kelbel, Salvatore Mercuri, and Henryk
Michalewski (obtained using an internal Gemini model at Google
DeepMind), in which a similar result is obtained in the case $p \ge 5$. The method used
there has some common features with ours but is also interestingly
different in a number of respects. A particularly strong feature of
their work is that in the case $\delta = 1$, the bound for Proposition
\ref{rank-cohomo} is independent of the characteristic (which,
however, cannot be $2$). This addresses a special case of a question
of Kazhdan and Ziegler from~\cite{KazhdanZiegler2018}.

BG thanks Terry Tao for conversations on this topic (some over 20 years ago). SP thanks Tamar Ziegler for helpful conversations on this topic as well.

The methods of the present paper seem capable of generalisation at
least as far as an analogous inverse theorem for the $U^5$-norm over
finite fields, a topic we intend to return to in future work.

\section{Deducing the \texorpdfstring{$U^4$}{U4}-inverse theorem}\label{sec:standard}

Throughout the rest of the paper, we will write $G := \F_p^n$. In this section, we
will show how to deduce Theorem~\ref{thm:main} from
Proposition~\ref{rank-cohomo}. This argument is completely standard,
and then the rest of the document is devoted to proving
Proposition~\ref{rank-cohomo}.

We will require a few preliminaries. For any quadratic map
$Q:G\to\mathbf{F}_p$, the quantity $\partial_{h_1,h_2}Q(x)$ does not
depend on $x$ (since $\partial_{h_1,h_2,h_3}Q(x)\equiv 0$ for all
$h_1,h_2,h_3\in G$) and is a bilinear function of $(h_1,h_2)$. Thus,
we can define $M_{Q}\in \Sym_n(\mathbf{F}_p)$ by
\begin{equation*}
  x^TM_{Q}y:=\partial_{x,y}Q(0)=Q(x+y)-Q(x)-Q(y)+Q(0).
\end{equation*}
The \textit{rank} of $Q$
is by definition the rank of $M_Q$. Note also that, for any $h\in G$,
the function $\partial_{h}Q(x)$ is affine-linear in $x$.

The starting point of the deduction is Lemma~\ref{lem:addstruct} below, which is
the analogue of the statement that if $f$ has large $U^3$-norm, then
there is a dense subset $H\subseteq G$ and a map $\phi:H\to G$
respecting many additive quadruples such that
$|\widehat{\Delta_hf}(\phi(h))|$ is large for all $h\in H$. For the
proof of this lemma, we will require the inverse theorem for the
$U^3$-norm with polynomial bounds, due to Gowers, Manners, Tao, and the first-named author as a consequence of Proposition~\ref{PFR}. Here is the statement.
\begin{theorem}\label{thm:U3}
  Let $\delta \in (0,1)$. Let $f:G\to\mathbf{C}$ be $1$-bounded and suppose that $\|f\|_{U^3}\geq\delta$. Then, there exists a polynomial
  $P:G\to\R/\Z$ of degree at most $2$ such that $|\E_{x\in G}f(x)e(P(x))|\gg\delta^{O(1)}$. Moreover, $P$ may be chosen to take values in $\frac{1}{p}\Z/\Z$.
\end{theorem}
We will also require the following standard bound for quadratic Gauss sums (see, for example, \cite[Lemma 3.3]{gowers-wolf}).
\begin{lemma}\label{lem:GaussSum}
  Let $Q:G\to\mathbf{F}_p$ be a quadratic polynomial of rank $R$. Then
$|\E_{x\in G}e_p(Q(x))|\leq p^{-R/2}$.
\end{lemma}

Now, we can state and prove the aforementioned Lemma~\ref{lem:addstruct}.
\begin{lemma}\label{lem:addstruct}
  Fix $p$ prime. Let $f:G\to \mathbf{C}$ be $1$-bounded and
  $\|f\|_{U^4}\geq\delta$ for some $\delta>0$. Then there is a subset
  $H\subseteq G$ of density at least $\delta^{16}/2$ and, for
  each $h\in H$, a polynomial $Q_h:G\to\mathbf{F}_p$ of degree at most
  $2$ for which $\left|\E_{x\in G}\Delta_hf(x)e_p(Q_h(x))\right|\gg \delta^{O(1)}$
  and such that, for $\gg \delta^{O(1)}|G|^3$ additive
  quadruples $h_1 + h_2 = h_3 + h_4$ in $H$, we have $\rk(Q_{h_1}+Q_{h_2}-Q_{h_3}-Q_{h_4})\ll \log(2/\delta)$.
\end{lemma}
\begin{proof}
  We proceed analogously to the proof of the
  $U^3$-inverse theorem. By hypothesis, we have
  \begin{equation*}
    \E_{h\in G}\|\Delta_hf\|_{U^3}^8=\|f\|_{U^4}^{16}\geq\delta^{16},
  \end{equation*}
  and thus, by the pigeonhole principle, there exists $H\subseteq G$ of density $\gamma \ge \delta^{16}/2$ for which $\|\Delta_hf\|_{U^3}^8\geq \delta^{16}/2$
  for all $h\in H$. It now follows from Theorem~\ref{thm:U3} that, for
  every $h\in H$, there exists a polynomial $Q_h:G\to\mathbf{F}_p$ of
  degree at most $2$ such that
  \begin{equation*}
    \big|\E_{x\in G}\Delta_hf(x)e_p(Q_h(x))\big|\gg\delta^{O(1)}.
  \end{equation*}
  
  Set $Q_h\equiv 0$ for $h\in G\setminus H$. Also define
  $\xi:G\to\mathbf{C}$ by $\xi(h)=0$ for all $h\in G\setminus H$ and,
  for all $h\in H$, let $\xi(h)$ be such that
  \begin{equation*}
    \xi(h)\E_{x\in G}\Delta_hf(x)e_p(Q_h(x))=\big|\E_{x\in G}\Delta_hf(x)e_p(Q_h(x))\big|,
  \end{equation*}
  so that $|\xi(h)|=1$ for such $h$. We then have, averaging the above over $h\in G$, that
  \begin{equation*}
    \E_{x,h\in G}\Delta_hf(x)e_p(Q_h(x))\xi(h)\gg\delta^{O(1)}\gamma.
  \end{equation*}

  Now, by the Cauchy--Schwarz inequality followed by a change of
  variables, the above implies that
  \begin{equation*}
    \E_{x,h_1,h_2\in G}\overline{\Delta_{h_2}f(x)}e_p\big(Q_{h_1}(x-h_1)-Q_{h_1+h_2}(x-h_1)\big)\Delta_{h_2}\xi(h_1)\gg\delta^{O(1)}\gamma^2,
  \end{equation*}
  and then an additional application of the Cauchy--Schwarz inequality
  followed by another change of variables yields that
  \begin{equation}\label{star-eq-1}
    \E_{x,h_1,h_2,h_3\in G}e_p\big(Q_{h_1}(x)-Q_{h_1+h_2}(x)-Q_{h_1+h_3}(x-h_3)+Q_{h_1+h_2+h_3}(x-h_3)\big)\Delta_{h_2,h_3}\xi(h_1)
  \end{equation}
 is at least $c\delta^{C}\gamma^4$, for $c$ and $C$ positive constants depending only on $p$. Note that, for
  fixed $h_1,h_2,h_3\in G$, we have that
  \begin{align*}
    \Big|\E_{x\in G}e_p\big(Q_{h_1}(x)-Q_{h_1+h_2}(x)-Q_{h_1+h_3}(x-h_3)&+Q_{h_1+h_2+h_3}(x-h_3)\big)\Big|\\
    &\leq p^{-\rk(Q_{h_1}-Q_{h_1+h_2}-Q_{h_1+h_3}+Q_{h_1+h_2+h_3})/2},
  \end{align*}
  using here Lemma~\ref{lem:GaussSum} and the fact that
  \begin{align*} & Q_{h_1}(x)-Q_{h_1+h_2}(x)-Q_{h_1+h_3}(x-h_3)+Q_{h_1+h_2+h_3}(x-h_3) \\ & = 
  Q_{h_1}(x)-Q_{h_1+h_2}(x)-Q_{h_1+h_3}(x)+Q_{h_1+h_2+h_3}(x)+\phi_{h_1,h_2,h_3}(x)\end{align*}
  for some affine-linear function $\phi_{h_1,h_2,h_3}:G\to
  \mathbf{F}_p$. Therefore the contribution to \eqref{star-eq-1}
coming from triples $(h_1,h_2,h_3)\in G^3$ for which
  $\rk(Q_{h_1}-Q_{h_1+h_2}-Q_{h_1+h_3}+Q_{h_1+h_2+h_3})>
  2\log_p(2/(c\delta^{C}\gamma^4))$ is certainly at most
  $\frac{1}{2}c\delta^C\gamma^4$. It follows that
  \[\rk(Q_{h_1}-Q_{h_1+h_2}-Q_{h_1+h_3}+Q_{h_1+h_2+h_3})\leq
  2\log_p(2/(c\delta^{C}\gamma^4))\] for at least
  $\frac{1}{2}c\delta^C\gamma^4|G|^3$ triples $(h_1,h_2,h_3)\in G^3$
  for which $\Delta_{h_2,h_3}\xi(h_1)\neq 0$. Since $\xi$ is supported on
  $H$, the conclusion of the lemma now follows.
\end{proof}

We will also require the following straightforward corollary of
Proposition~\ref{rank-cohomo}.

\begin{corollary}\label{cor:rank-cohomo}
Let $r \in \N$ and $\delta \in (0,1)$. Let $A \subseteq \mathbf{F}_p^n$ and suppose that $M: A \to \Sym_n(\F_p)$. Suppose that there are at
  least $\delta |G|^3$ additive quadruples $h_1 + h_2 = h_3 + h_4$ in $A$ for which $\rk(M(h_1) + M(h_2) - M(h_3)-M(h_4)) \le r$.
  Then there is an affine linear map
  $\tilde M : \F_p^n \rightarrow \Mat_n(\F_p)$ and a subset
  $A' \subseteq A$ with $|A'| \ge \delta^{O(1)} p^{-O(r)}|G|$ such that
    $\rk (M(x) - \tilde M(x)) \ll r + \log(2/\delta)$
  for all $x \in A'$.
\end{corollary}
\begin{proof}
  We will parametrize the additive quadruples in $A$ by
  $x,x+h,x+k,x+h+k$, so that the assumption says that $\rk(\partial_{h,k}M(x))\leq r$
  for at least $\delta |G|^3$ triples $(x,h,k)\in G^3$ for which
  $x,x+h,x+k,x+h+k\in A$. By the pigeonhole principle, there exists
  $x\in A$ such that $\rk(\partial_{h,k}M(x))\leq r$ for at least
  $\delta |G|^2$ pairs $(h,k)\in G^2$ for which $x+h,x+k,x+h+k\in
  A$. Fix this $x$.

  Set, for each $h\in A-x$, $M'(h):=\partial_hM(x)$, and note that
  \begin{equation*}
   (\cob{1}M')(h,k) =  M'(h)+M'(k)-M'(h+k)=\partial_{h,k}M(x)
  \end{equation*}
  for all $h,k,h+k\in A-x$. Thus, we have
  $\rk((\cob{1}M')(h,k))\leq r$ for at least $\delta |G|^2$ pairs
  $(h,k)\in G^2$ for which $h,k,h+k\in A-x$.

  We would now like to apply Proposition~\ref{rank-cohomo}, but cannot
  immediately do so because $A-x$ is not necessarily symmetric. However, if
  we set $B:=(A-x)\cup(x-A)$ and define $M'(h):=-M'(-h)$ for
  $h\in(x-A)\setminus (A-x)$, then $B$ is symmetric, has density at
  least $\delta$, and $\rk((\cob{1}M')(h,k))\leq r$ for at least
  $\delta |G|^2$ pairs $(h,k)$ for which $h,k,h+k\in B$. We can
  therefore apply Proposition~\ref{rank-cohomo} to get an affine
  linear map $\tilde{M}' : \F_p^n \rightarrow \Mat_n(\F_p)$ and a
  subset $B' \subseteq B$ with $|B'| \ge \delta^{O(1)} p^{-O(r)} |G|$
  such that $\rk(M'(h) - \tilde{M}'(h)) \ll r + \log(2/\delta)$ for all $h\in B'$. By the pigeonhole principle, at least one of $B'\cap (A-x)$ or
  $B'\cap \big((x-A)\setminus(A-x)\big)$ has density $\gg\delta^{O(1)} p^{-O(r)}$ in $G$.

  In the first case, we set $A':=x+\big(B'\cap(A-x)\big)$ and, for each
  $a\in G$, $\tilde{M}(a):=M(x)-\tilde{M}'(a-x)$. Then, we have
  \begin{align*}
    \rk(M(a)-\tilde{M}(a))&=\rk\big(M(a)-M(x)+\tilde{M}'(a-x)\big)\\
    &=\rk\big(M'(a-x)-\tilde{M}'(a-x)\big) \ll r + \log(2/\delta)
  \end{align*}
  for all $a\in A'$. Since $A'$ has density
  $\gg \delta^{O(1)} p^{-O(r)}$, this yields the conclusion of the
  corollary. The second case is handled similarly, and we leave the details to the reader.
\end{proof}

To complete the proof of Theorem~\ref{thm:main} using
Proposition~\ref{rank-cohomo}, we will require a
symmetrisation and integration argument. This is essentially well-known and standard at this point though finding a convenient reference is not straightforward, especially for the low characteristic cases. 

\begin{lemma}\label{lem:symmetrization}
 Let $\delta \in (0,1)$. Suppose that $f:G\to\mathbf{C}$ is $1$-bounded. Suppose that there exists a trilinear form $T:G^3\to\mathbf{F}_p$ for which
  \begin{equation*}
    \big|\E_{x,h_1,h_2,h_3\in G}\Delta_{h_1,h_2,h_3}f(x)e_p(T(h_1,h_2,h_3))\big|\geq\delta.
  \end{equation*}
  Then, there exists a polynomial $P :G\to\R/\Z$ of degree at most $3$ such that
  \begin{equation*}
    |\E_{x\in G}f(x)e(P(x))|\gg\delta^{O(1)}.
  \end{equation*}
\end{lemma}
\begin{proof}
See Appendix \ref{sec:sym}. 
\end{proof}
Now, we can prove that Theorem~\ref{thm:main} follows from
Proposition~\ref{rank-cohomo}.  
\begin{proof}[Proof of Theorem~\ref{thm:main}]
  By Lemma~\ref{lem:addstruct} followed by
  Corollary~\ref{cor:rank-cohomo}, there exists a subset $H\subseteq G$
  of density $\gamma\gg\delta^{O(1)}$, an affine map
  $\phi:G\to \Mat_n(\mathbf{F}_p)$ and, for each $h\in H$, a
  polynomial $Q_h:G\to\mathbf{F}_p$ of degree at most $2$ for which
$\left|\E_{x\in G}\Delta_hf(x)e_p(Q_h(x))\right|\gg \delta^{O(1)}$ and
  $\rk(M_{Q_h}-\phi(h))\ll\log(2/\delta)$ for all
  $h\in H$. Set, for all $h\in H$,
  $V_h:=\ker(M_{Q_h}-\phi(h))$, so $V_h$ is a subspace of $G$ and $\codim{V_h}\ll\log(2/\delta)$. Note that
  \begin{equation}\label{eq:kern}
    Q_h(x)-Q_h(x+k)-Q_h(x+\ell)+Q_h(x+k+\ell)-\ell^T\phi(h)k=0
  \end{equation}
  for all $k\in V_h$ and $x,\ell\in G$.

  Now, note that we have, by the triangle inequality followed by the
  Cauchy--Schwarz inequality and a change of variables, that
  \begin{align*}
    \delta^{O(1)}&\ll \E_{a+V_h\in G/V_h}\big|\E_{x\in a+V_h}\Delta_hf(x)e_p(Q_h(x))\big| \\
     &\leq \left(\E_{a+V_h\in G/V_h}\E_{x,x+k\in a+V_h}\Delta_{h,k}f(x)e_p(Q_h(x)-Q_h(x+k))\right)^{1/2} \\
     &=\left(\E_{a+V_h\in G/V_h}\E_{x,x+k\in a+V_h}\Delta_{h,k}f(x)e_p(-x^T\phi(h)k+Q_h(0)-Q_h(k))\right)^{1/2} \\
     &=\left(\E_{k\in V_h}\E_{x\in G}\Delta_{h,k}f(x)e_p\bigl(-x^T\phi(h)k+Q_h(0)-Q_h(k)\bigr)\right)^{1/2}
  \end{align*}
  for each $h\in H$, where the first equality comes from
  applying~\eqref{eq:kern} with $\ell=-x$. We now apply the
  Cauchy--Schwarz inequality again to double the $x$ variable and
  obtain that
  \[
     \E_{k\in V_h}\big|\E_{x\in G}\Delta_{h,k}f(x)e_p\bigl(-x^T\phi(h)k\bigr)\big|^2\gg\delta^{O(1)}.
  \]
  Averaging over $h\in H$, extending the average over
  $k\in V_h$ to an average over all of $G$, extending the average over $h\in H$ to one over all $h\in G$ using nonnegativity, and then using the bounds
  $|H|\gg\delta^{O(1)}|G|$ and $\codim{V_h}\ll\log(2/\delta)$ gives
  \begin{equation*}
    \E_{h,k\in G}\big|\E_{x\in G}\Delta_{h,k}f(x)e_p\bigl(-x^T\phi(h)k\bigr)\big|^2\gg\delta^{O(1)}.
  \end{equation*}
  Now, since $\phi$ is affine, we can write it as
  $\phi(h)=\dot{\phi}(h)+\phi(0)$ where $\dot{\phi} = \phi - \phi(0):G\to \Mat_n(\mathbf{F}_p)$ is the linear part of $\phi$. Then 
  $x^T\phi(h)k=x^T\dot{\phi}(h)k+x^T\phi(0) k$ for all
  $x,h,k\in G$. Expanding the square and making a change of variables
  then yields that
  \begin{equation*}
    \E_{x,h,k,\ell\in G}\Delta_{h,k,\ell}f(x)e_p\bigl(T(h,k,\ell)+\ell^T\phi(0) k\bigr)\gg\delta^{O(1)},
  \end{equation*}
  where we set $T:G^3\to\mathbf{F}_p$ to be the trilinear form
  $T(h,k,\ell)=\ell^T\dot{\phi}(h)k$.

  It follows from the above and the triangle inequality that
  \begin{equation*}
    \E_{k,\ell\in G}\big|\E_{x,h\in G}\Delta_{h,k,\ell}f(x)e_p(T(h,k,\ell))\big|\gg\delta^{O(1)}.
  \end{equation*}
 Note, however, that
  \begin{equation*}
    \E_{x,h\in G}\Delta_{h,k,\ell}f(x)e_p(T(h,k,\ell))=\big|\E_{x\in G}\Delta_{k,\ell}f(x)e_p(-T(x,k,\ell))\big|^2
  \end{equation*}
 is real and nonnegative. Thus,
  \begin{equation*}
    \E_{x,h,k,\ell\in G}\Delta_{h,k,\ell}f(x)e_p(T(h,k,\ell))\gg\delta^{O(1)},
  \end{equation*}
  and Theorem~\ref{thm:main} now follows from Lemma~\ref{lem:symmetrization}.
\end{proof}

\section{Covering subspaces}\label{sec:covering}

In this section, $p$ can be any prime. Unspecified constants may depend on $p$. Our main aim is to  establish Proposition \ref{prop:subspaces}. In fact, we will need the following technical variant.

\begin{proposition}\label{prop:subspaces-tech}
  Let $r \ge 1$. Let $V, V'$ be independent random subspaces of
  $\F_p^n$. Let $\mathscr{E}$ be an event with
  $\P(\mathscr{E})=\eps>0$ on which $\dim V, \dim V' \le r$. Then
  there is a (deterministic) subspace $W$ with
  \begin{equation}\label{W-dimension-bound} \dim W \ll r + \log(2/\eps)  \end{equation}
  such that
\begin{equation}\label{eq411} \P(\mathscr{E} , V \cap V' \subseteq W) \ge \eps^{O(1)} p^{-O(r)}.\end{equation}
\end{proposition}
Note that Proposition \ref{prop:subspaces} is the case where $\mathscr{E}$ is trivial and $\eps = 1$.

Proposition \ref{prop:subspaces-tech} is a fairly short deduction from
the following surprisingly simple-to-state proposition which, like
Proposition \ref{prop:subspaces}, we are not aware of having been
previously stated.

\begin{proposition}\label{covering-lemma}
  Let $A \subseteq \F_p^n$ be a set of size $N\geq 1$. Then there exist
  subspaces $V_1,\dots, V_k$, $k \le N^{O(1)}$, with
  $\dim V_i \ll \log N$ for each $i=1,\dots,k$, covering all subspaces
  contained in $A$: that is, if $W \subseteq A$ is a subspace then
  $W \subseteq V_i$ for some $i$.
\end{proposition}

The proof of Proposition \ref{covering-lemma} uses entropy
methods. Perhaps surprisingly, given that its formulation seemingly
involves no set addition, it uses the entropic variant of the
Polynomial Freiman Ruzsa conjecture \cite{GGMT-fp}, as well as the
entropic Balog--Szemer\'edi--Gowers theorem. For a brief overview of
the relevant information-theoretic ingredients and definitions, see
Appendix \ref{ent-app}. We simply note here that our definition of
$\ent{X}$ uses log to the base $p$ rather than the more traditional
natural logarithm, since this is most convenient for the present
situation.

Proposition~\ref{covering-lemma} will be a consequence of the
following key lemma.

\begin{lemma}\label{ent-subspaces-prop}
  Suppose that $V$ is a random subspace of $\F_p^n$, selected
  according to some probability distribution $\mu$ on subspaces \textup{(}not
  necessarily the uniform one\textup{)}. Consider the random variable $X$
  defined as follows: pick $V$ at random from the given distribution
  on subspaces, and then pick $X$ uniformly from $V$. Then there is a
  \textup{(}deterministic\textup{)} subspace $W \le \F_p^n$ such that
\begin{equation}\label{dimension-bd} \dim W \le C_p \ent{X}\end{equation}
and
\begin{equation}\label{prob-bd} \P_{\mu}(V \subseteq W) \ge \frac{1}{2} p^{-C_p \ent{X}}, \end{equation}
where we can take $C_p = O(p^6)$.
\end{lemma}

We first show how Proposition \ref{covering-lemma} follows from this. 

\begin{proof}[Proof of Proposition \ref{covering-lemma}]
  Let the random subspace $V$ be uniformly selected from among all
  subspaces $W \subseteq A$. The variable $X$ takes values in $A$, and
  so
  \[
    \ent{X} \le \log_p N.
  \]
  It follows from Lemma \ref{ent-subspaces-prop} that there is some
  subspace $V_1$, $\dim V_1 \ll \log N$, containing at least a
  proportion $\frac{1}{2} N^{-C_p}$ of the subspaces $W$.

  Now iterate this argument, but now taking $V$ to be uniformly
  selected from among all subspaces $S \subseteq A$ that are not
  contained in $V_1$. After $k$ iterations, we have subspaces
  $V_1,\dots, V_k$, $\dim V_i \ll \log N$, that cover all but a
  proportion $(1 - \frac{1}{2} N^{-C_p})^k$ of the subspaces
  $S$.

  However, the total number of $S$ is not huge: each has dimension at
  most $\log_p N$ (being contained in $A$) and so can be specified by
  a selection of at most $\log_p N$ elements of $A$. Therefore the
  number of such subspaces is certainly at most $N^{1 + \log_p N}$. Choosing $k$
  such that
  \[
    (1 - \frac{1}{2} N^{-C_p})^k N^{1 + \log_p N} < 1
  \]
  then leaves no subspace uncovered, and $k = \lceil 2pN^{C_p + 1}\rceil$ is amply enough for this.
\end{proof}

We next turn to the proof of Lemma~\ref{ent-subspaces-prop}. The following is the rough idea of the argument. The basic strategy is to proceed by induction on $\H[X]$, thus we seek ways to replace the distribution $\mu$ by another distribution with a smaller $\H[X']$, but still capturing some of the underlying structure. We consider conditionally independent copies $X_1, X_2$ of $X$ given $V$  (that is, first sample $V$, and then take $X_1, X_2$ to be
independent copies of $U_V$). Note that the three variables $X_1, X_2, X_1 + X_2$ have the same distribution. Consider the mutual information $\I(X_1 : X_2)$ (see \eqref{mutual-information-def}). There are two opposing regimes. 
  
The first is that $\I(X_1 : X_2) \approx 0$, which means that $X_1, X_2$ are close to independent. The fact that $X_1, X_2, X_1 + X_2$ have the same distribution then means that $X$ is behaving like a random variable supported on a set with small (statistical) doubling. By entropic variants of additive combinatorics tools (Balog-Szemer\'edi-Gowers and PFR), there is a subspace $H$ which has large interaction with the effective range of $X$, and we can obtain a decreased value of $\H[X']$ by quotienting.

The second regime is that $\I(X_1:X_2) \approx \H[X]$, which means that $X_1$ essentially determines $X_2$. This occurs when (for instance) the $V$s all have small dimension and are skew. In this case we isolate one of the subspaces by conditioning on $X_1 + X_2 = z$ for some $z$.

\begin{proof}[Proof of Lemma~\ref{ent-subspaces-prop}]
  We will proceed by induction on $\ent{X}$ in the following manner. Let
  $h_i := \frac{1}{2}(1 - \eta)^{-i}$, $i = 0,1,2,\dots$, be a sequence
  of thresholds with $\eta = c p^{-6}$ to be specified later, and
  suppose that the statement has been proven for all $X$ with
  $\ent{X} \le h_i$. We will then establish the statement for all $X$
  with $\ent{X} \le h_{i+1}$.

  We begin by establishing the base case $h_0 = \frac{1}{2}$. By
  construction and \eqref{uniform} we have
  \[
    \ent{X \mid V = H} = \dim H
  \]
  for any fixed subspace $H$, and so 
  \[
    \ent{X \mid V} = \E_{\mu} \dim V.
  \]
  Therefore, if $\ent{X} \le h_0$ then 
  \[
    \E_{\mu} \dim V = \ent{X \mid V} \le \ent{X} \le \tfrac{1}{2},
  \]
  which means that $\dim V = 0$ with probability at least
  $\frac{1}{2}$. The lemma then follows in this case by taking
  $W = \{0\}$, and this establishes the base case of the induction.

  Now suppose we know the desired result for random variables with
  entropy up to the threshold $h_i$, and suppose that
  $\ent{X} \le h_{i+1}$.

  Let $X_1, X_2$ be conditionally independent copies of $X$ given $V$, and set $Z := X_1 + X_2$. Applying the
  entropic Balog--Szemer\'edi--Gowers theorem (Theorem \ref{ent-bsg-thm}), we have
\begin{align*} \sum_z p_{Z}(z) \dist{X_1 \mid Z=z}{X_2 \mid Z=z} &  \leq 3 \I(X_1 : X_2) + 2\ent{X_1 + X_2} - \ent{X_1} - \ent{X_2} \\ & = 3 \I(X_1 : X_2),\end{align*}
noting here that $X_1, X_2$, and $X_1 + X_2$ all have the same distribution and hence the same entropy. Here, $\dist{X}{Y}$ denotes entropic Ruzsa distance and $\I(X : Y)$ the mutual information between variables $X$ and $Y$, defined in \eqref{ruzsa-def} and \eqref{mutual-information-def} respectively.

Applying entropic PFR (Proposition \ref{PFR} (2)), for each $z$ we may locate a subspace $H_z \le \F_p^n$ such that
\[ \dist{X_1 \mid Z = z}{U_{H_z}} \le Cp^3 \dist{X_1 \mid Z=z}{X_2 \mid Z=z}.\]
From the above, it follows that 
\begin{equation}\label{eq10} \sum_z p_{Z}(z) \dist{X_1 \mid Z=z}{U_{H_z}} \le 3Cp^3 \I(X_1 : X_2).\end{equation}
Denote by $\pi_z$ the projection to $\F_p^n / H_z$, and set
\[
  F(z) := \ent{\pi_z(X_1) \mid Z = z}.
\]
By Lemma \ref{ent-group-homs} we have
$\ent{\pi_z(X_1) \mid Z = z} \le 2 \dist{X_1 \mid  Z = z}{U_{H_z}}$, and so
\eqref{eq10} implies that
\begin{equation}\label{eq11} \sum_z p_{Z}(z) F(z) \le 6Cp^3 \I(X_1 : X_2).\end{equation}
We also have
\begin{align}\nonumber \sum_z p_Z(z) F(z) = \sum_z p_Z(z)\ent{\pi_z(X_1) \mid Z = z} & \le \sum_z p_Z(z)\ent{X_1  \mid Z = z}  = \ent{X_1 \mid Z} \\ & = \ent{X_1} - \I(X_1 : Z) =  \ent{X} - \I(X_1 : X_2),\label{eq12}\end{align}
where in the last equality we observed that $\ent{X_1} = \ent{X}$ and that
$(X_1, X_1 + X_2)$ and $(X_1, X_2)$ have the same distribution.

By taking whichever of the two inequalities \eqref{eq11}, \eqref{eq12}
is better, we have
\begin{equation}\label{eq13} \sum_z p_Z(z) F(z) \le \big(1 + \frac{1}{6Cp^3}\big)^{-1} \ent{X}.\end{equation}
Now by \eqref{diff-h}, we have 
\[ \dim H_z = \ent{U_{H_z}} \le \ent{X_1 \mid Z = z} + 2 \dist{X_1 \mid Z = z}{U_{H_z}},\]
and so
\[ \sum_z p_Z(z) \dim H_z \le \ent{X_1 \mid Z} + 6Cp^3 \I(X_1 : X_2) \le
  12Cp^3 \ent{X},\] using here that $\ent{X_1 \mid Z} \le \ent{X}$. For
sufficiently small $\eta = cp^{-6}$ it follows that
\[
  \sum_z p_Z(z) \big(F(z) + \eta \dim H_z + \eta \log_p \frac{1}{\P(Z
    = z)}\big) \le (1 - \eta) \ent{X}.
\]
We may therefore select $z$ so that
\begin{equation}\label{selected-z} F(z) + \eta \dim H_z+ \eta \log_p\frac{1}{\P(Z = z)} \le (1 - \eta) \ent{X}.\end{equation}
Note, in particular, that since $\ent{X} \le h_{i+1}$, by the definition
of the thresholds $h_i$ we have $F(z) \le h_i$.

We now work in $\F_p^n/H_z \cong \F_p^{n'}$ with the aim of applying
the inductive hypothesis. We take the random subspace $V'$ to be
$\pi_z(V)$, where $V$ is sampled conditioned on $Z = z$, that is to
say according to the law
\[
  \mu_z(S) := \P(V = S \mid Z = z) = \frac{\P(Z = z \mid V = S)
    \mu(S)}{\P(Z = z)} = \frac{1_{z \in S} p^{-\dim S} \mu(S)}{\P(Z =
    z)}.
\]
Now we have
\[
  \P(X_1 = x \mid V = S, Z = z) = \frac{\P(X_1 = x, X_2 = z - x \mid V =
    S)}{\P(Z = z \mid V = S)} = 1_{x \in S}\frac{|S|^{-2}}{|S|^{-1}} =
  1_{x \in S}\frac{1}{|S|},
\]
that is to say $X_1$ is still uniform on
$S$ conditional on $V = S$ and $Z = z$. Pushing down by $\pi_z$, we
see that $\pi_z(X_1)$ is uniform on $\pi_z(S)$, again conditional on
$V = S$ and $Z = z$. It follows that if we sample $V'$ as above and
then sample $X'$ to be uniform on $V'$, we have $X' \sim (\pi_z(X_1) \mid Z = z)$
in distribution, and in particular $\ent{X'} = F(z) \le h_i$ by
recalling that $F(z) = \ent{\pi_z(X_1) \mid Z = z}$.

Applying the inductive hypothesis, we obtain a (deterministic)
subspace $W' \le \F_p^{n'} = \F_p^n/H_z$ satisfying
\eqref{dimension-bd} and \eqref{prob-bd}, that is to say
\begin{equation}\label{eq14} \dim W' \le C_p \ent{X'}\end{equation}
and
\begin{equation}\label{eq15} \P_{\mu_z}(\pi_z(V) \subseteq W') \ge \tfrac{1}{2} p^{-C_p \ent{X'}} = \tfrac{1}{2} p^{-C_p F(z)}.\end{equation}
To conclude the proof we simply take $W = \pi_z^{-1}(W')$. The
conditions $\pi_z(V) \subseteq W'$ and $V \subseteq W$ are equivalent
and so we have
\[
\P_{\mu}(V \subseteq W)  \ge \P(V \subseteq W, Z = z) = \P(Z = z) \P_{\mu_z}(V \subseteq W)  \ge \tfrac{1}{2} p^{-C_p F(z) - \log_p \frac{1}{\P(Z = z)}}.
\]
This is $\ge \frac{1}{2} p^{-C_p \ent{X}}$ by \eqref{selected-z} (provided $C_p \ge 1/\eta$), which shows \eqref{prob-bd}.

Finally, by \eqref{selected-z} and \eqref{eq14} we have
\[
  \dim W \le \dim W' + \dim H_z \le C_p \ent{X'} + \dim H_z = C_p F(z) + \dim H_z \le C_p \ent{X},
\]
again provided $C_p \ge 1/\eta$. This shows \eqref{dimension-bd}.
\end{proof}

We finish this section by proving Proposition \ref{prop:subspaces-tech}.
\begin{proof}[Proof of Proposition \ref{prop:subspaces-tech}]
  Set $f(x) := \P(x \in V,\, \dim V \le r)$ (that is, the probability in
  the random choice of $V$ that both $x \in V$ and $\dim V \le r$). We
  have $\sum_x f(x) \le p^r$. Thus, if we set
  $A := \{ x : f(x) \ge \frac{1}{2}\eps p^{-r}\}$ then
  $|A| \le 2p^{2r}/\eps$ by Markov's inequality. Now, since $V, V'$
  are independent, we have
\begin{align*} \P(\mathscr{E}, V \cap V' \not\subseteq A) & \le \sum_{x \notin A} \P(x \in V, \, \dim V \le r) \P(x \in V', \, \dim V' \le r) \\ & \le\tfrac{1}{2}\eps p^{-r} \sum_{x \notin A} \P(x \in V', \, \dim V' \le r)   \le  \tfrac{1}{2}\eps p^{-r} \cdot p^r = \eps/2, \end{align*}
and consequently $\P(\mathscr{E}, \, V \cap V' \subseteq A) \ge \eps/2$.
Applying Proposition \ref{covering-lemma}, we obtain subspaces
$V_1,\dots, V_k$, $k \ll p^{O(r)}\eps^{-O(1)}$,
$\dim V_i \ll r + \log(2/\eps)$, covering all subspaces contained in
$A$. Now simply take $W$ to be one of the $V_i$ such that
\eqref{eq411} holds, which clearly exists by the pigeonhole principle.
\end{proof}

\section{The cohomology problem - motivation and outline}\label{overview-sec}

The remaining task in the paper is to prove Proposition \ref{rank-cohomo}. In this section, we provide some motivation for the argument, and an overview of the rest of the paper.

We introduce the following nonstandard piece of notation. If
$V, W \le \F_p^n$ are subspaces, then $\Spn{V}{W}$ denotes the
subspace of $\Mat_n(\F_p)$ consisting of matrices $M = M_1 + M_2$
where the column space of $M_1$ is contained in $V$ and the row space
of $M_2$ is contained in $W$. An alternative way to think about this (which we will also use) is as
follows. Identify $G\otimes G$ with $\Mat_n(\mathbf{F}_p)$ via the map
that takes elementary tensors $x\otimes y$ to $xy^T$. Then
\begin{equation}\label{spn-def} \Spn{V}{W} = V \otimes G + G \otimes W.\end{equation}
We will use basic linear-algebraic properties of $\Spn{V}{W}$
repeatedly in the paper, and these are collected in Appendix
\ref{span-appendix} for convenience.

We caution that the following section is a sketch, and some statements are not quite true as stated. Recall the definition of the coboundary
\[ 
(\cob{1}M)(x,y) :=  M(x) + M(y) - M(x+y).
\]
We now explain the strategy for proving Proposition \ref{rank-cohomo}, focussing in the first instance on the case $A = G$, $\delta = 1$, or in other words assuming that 
\begin{equation}\label{rkg-r} \rk((\cob{1} M)(x,y)) \le r\end{equation} for all $x, y \in G$. This case already contains most of the more algebraic ideas of the proof. Suppose also that $M(-x) = -M(x)$ always.

Throughout the rest of the paper, it is very helpful to note that \eqref{rkg-r} comes with six-fold symmetry. To explain this, we first make the following definition.

\begin{definition} We define an action of the symmetric group $S_3$ on $G^2$ as follows. Embed $G^2$ into $\{(x, y, z) \in G^3 : x + y + z = 0\}$ via $(x,y)\mapsto (x,y,-x-y)$, and consider the obvious action of $S_3$ on this space. (If $G$ were $\C$, this would realize the standard representation of $S_3$.) Write $(x, y)^{\sigma}$ for the image of $(x,y)$ under $\sigma \in S_3$. Thus, for example, if $\sigma=(13)$ then $(x, y)^{\sigma} = (-x - y, y)$.  \end{definition}

The full orbit of $(x,y)$ under $S_3$ consists of $(x,y), (y,x), (x,z), (z,x), (y,z), (z,y)$ where $z := -x - y$. One may observe that, since \eqref{rkg-r} is equivalent to $\rk (M(x) + M(y) + M(z)) \le r$, this relation automatically implies that \begin{equation}\label{six-fold-d1} \rk((\cob{1}M)((x,y)^{\sigma})) \le r\end{equation} for all $\sigma \in S_3$.

Our discussion in this section is a not entirely rigorous sketch, to the point that it is convenient to assume the following false statement. In practice it will be replaced by the (true) Proposition \ref{prop:subspaces} (or, more accurately, the technical variant in Proposition \ref{prop:subspaces-tech}).\vspace*{10pt}

\textbf{False statement\footnote{This statement really is false by considering the diagonal intersections $U_x \cap U_x$ for $U_x=\spn(x)$. A more serious example involves taking the $U_x$ to be all subspaces of $\F_p^n \otimes \F_p^n$ of one of the two forms $e_i \otimes \F_p^n$ or $\F_p^n \otimes e_j$, where $\{e_1,\dots, e_n\}$ is a basis for $\F_p^n$.}} \emph{Suppose that $U_x$, $x \in G$, are subspaces with $\dim U_x \le r$ for all $x$. Then there is some subspace $V \le G$, $\dim V \ll r$, that contains all pairwise intersections $U_x \cap U_{x'}$.}\vspace*{10pt}

Proposition \ref{rank-cohomo} asks us to show that
\begin{equation}\label{mmf} M(x) = \tilde M(x) + F(x)\end{equation} where $t \mapsto \tilde M(t)$ is affine-linear and $\rk F(x) \ll r+1$ for all $x$ in a set of size $\gg p^{-O(r)}|G|$. To motivate the argument, let us first imagine that \eqref{mmf} is true for \emph{all} $x \in G$. By noting that $\rk((\tilde{M}+F)(0))=\rk M(0)=\rk((\cob{1}M)(0,0))\leq r$, we may assume that $\tilde{M}$ is linear upon replacing $F$ by $\tilde{M}(0)+F$. Let subspaces $U_x$, $\dim U_x \ll r+1$, be such that $F(x) \in U_x \otimes U_x$, for all $x \in G$. Using the linearity of $\tilde M$, we have 
\begin{equation}\label{cohomo-equiv} (\cob{1}(M- F))(x,y) =  0,\end{equation}  which implies that
\begin{equation}\label{cuxy} (\cob{1}M)(x,y) - F(x) = F(y) - F(x + y) \in \Spn{U_y}{U_{x + y}}.\end{equation} This already suggests an intermediate problem, potentially easier than Proposition \ref{rank-cohomo} itself.

\begin{problem}\label{prob41} Assuming \eqref{rkg-r}, find subspaces $(U_x)_{x \in G}$, $\dim U_x \ll r+1$, $U_{-x} = U_x$, and a function $F : G \rightarrow \Mat_n(\F_p)$ such that $F(x) \in U_x \otimes U_x$ and
\begin{equation}\label{cxy-fx} (\cob{1}M)(x,y) - F(x) \in \Spn{U_y}{U_{x+y}},\end{equation} for all $x, y \in G$.\end{problem}

The rest of this outline is divided into three steps. The first two outline how we solve Problem \ref{prob41}, and Step \ref{step:3} shows how Proposition \ref{rank-cohomo} follows. In each case the assertion will only be true up to quotienting by a subspace $V$ of dimension $O(r)$, and even then we caution that the statements are slightly inaccurate due to the use of the False Statement above. Careful statements may of course be found in the subsequent technical sections. \vspace*{10pt}

\proofstep\label{step:1} Show \eqref{cxy-fx}, but with $F(x)$ replaced by a function of two variables. Equivalently, show that for a suitable choice of subspaces $(U_x)_{x \in G}$,
\begin{equation}\label{step1-outcome} (\cob{1}M)(x,y) \in  (U_x \otimes U_x) + \Spn{U_y}{U_{x+y}}.  \end{equation}

\proofstep\label{step:2} Take a specific function $J(x, y) \in U_x \otimes U_x$ such that $(\cob{1} M)(x,y) - J(x, y) \in \Spn{U_y}{U_{x + y}}$. If we can show (after appropriate quotienting by a subspace $V$) that $J(x,y)$ can be taken to depend on the first variable $x$ only, we have solved Problem \ref{prob41}. This involves establishing identities of the form $J(x, y) \equiv J(x, t) \md{\Spn{V}{V}}$, and here the key tool is the $2$-cocycle equation \eqref{d1d2}, which we discuss in more detail below.

\proofstep\label{step:3} This is to finish the argument, going from Problem \ref{prob41} to Proposition \ref{rank-cohomo} itself.\vspace*{10pt}

We now give outlines of each of Steps \ref{step:1}, \ref{step:2} and \ref{step:3}.\vspace*{10pt}

\emph{Step \ref{step:1}, Outline.}  Fix $z \in G$. Applying the False Statement to the family of subspaces \[\im \big((\cob{1}M)(x, -z - x)\big),\qquad x\in G,\]  gives a subspace $W_z$, $\dim W_z \ll r$, such that 
\[ \im \big( (\cob{1}M)(x, -z - x)\big) \cap \im \big((\cob{1}M)(x', -z - x')\big) \subseteq W_z\] for all $x, x'$. 
Let $k \in G$ be arbitrary. Changing variables, we have
\begin{equation}\label{4991} \im \big((\cob{1}M)(x,y)\big) \cap \im \big((\cob{1}M)(x + k, y - k)\big) \subseteq W_{-x - y}\end{equation} for all $x,y, k$.
Now we observe the relation
\begin{equation}\label{first-rel}  (\cob{1}M)(x, y) - (\cob{1}M)(x + k , y - k) =  \partial_k M(x) - \partial_k M(-y)\end{equation} 
From this and the assumption, and setting $y = 0$, 
\[ \rk \big( \partial_k M(x) - \partial_k M(0) \big) \le 2r.\]
Set $V_x := \im (\partial_k M(x) - \partial_k M(0))$, so $\dim V_x \le 2r$. Since the matrices are symmetric, 
\[ \big(\partial_k M(x) - \partial_k M(0)\big) V_x^{\perp} = 0.\]
Similarly
\[ \big(\partial_k M(0) - \partial_k M(-y)\big) V_{-y}^{\perp} = 0.\]
Adding, we obtain
\[ \big(\partial_k M(x) - \partial_k M(-y)\big) (V_x + V_{-y})^{\perp} = 0.\]
From \eqref{first-rel},
\[ \big(  (\cob{1}M)(x, y) - (\cob{1}M)(x + k , y - k)\big)(V_x + V_{-y})^{\perp} = 0. \]
By \eqref{4991}, 
\[ (\cob{1}M)(x, y)(V_x + V_{-y})^{\perp} \subseteq W_{-x - y}.\] By simple linear algebra (see Lemma \ref{lem:stray} below), it follows that 
\[ (\cob{1}M)(x, y) \in \Spn{V_x + V_{-y}}{W_{-x - y}}.\]
Setting
\[ U_g := V_g + V_{-g} + W_g + W_{-g},\] for all $g\in G$, we have $U_{-g} = U_g$ and
\begin{equation}\label{step1-pre} (\cob{1}M)(x, y) \in \Spn{U_x + U_{y}}{U_{z}},\end{equation} where $z = -x - y$. This is not yet \eqref{step1-outcome}. However, we may gain additional information by observing that the left-hand side is invariant under the action of $S_3$, but the right-hand side is not. This means that \eqref{step1-pre} may be upgraded to 
\begin{equation}\label{step1-symmed} (\cob{1}M)(x,y) \in \Spn{U_{h_1} + U_{h_2}}{U_{h_3}}\end{equation} for any permutation $(h_1, h_2, h_3)$ of $(x, y, z)$. In particular, we also have
\[ (\cob{1}M)(x, y) \in \Spn{U_x + U_{z}}{U_{y}}.\]
Since $M$ is symmetric, 
\begin{equation}\label{step1-pre-rearrange} (\cob{1}M)(x, y) \in \Spn{U_y}{U_x + U_{z}}.\end{equation}
The two statements \eqref{step1-pre} and \eqref{step1-pre-rearrange} together yield
\[ (\cob{1}M)(x,y) \in \Spn{U_x + U_y}{U_{z}} \cap \Spn{U_y}{U_x + U_{z}}.\]
Finally, the linear-algebraic identity~\eqref{spn-lemma-2} gives
\[ (\cob{1}M)(x,y) \in  (U_x \otimes U_x) + \Spn{U_y}{U_{z}},  \] which is the desired result.\vspace*{10pt}

\emph{Step \ref{step:2} Outline.} Pick a function $J : G^2 \rightarrow \Mat_n(\F_p)$ such that $J(x,y) \in U_x \otimes U_x$ and 
\begin{equation}\label{step1-j} (\cob{1}M)(x, y) - J(x, y) \in \Spn{U_y}{U_{x + y}}.\end{equation}
That this is possible is the outcome of Step 1. Our aim in Step 2 is to show that, in a suitable sense, $J$ does not depend on the second variable. To this end, we look at showing that $J(x,y) = J(x, t)$ (modulo a suitable subspace) where $t \in G$ is arbitrary.

The key tool will be the cocycle identity $\cob{2}\cob{1}M \equiv 0$, that is to say\footnote{This cocycle identity is more usually written  $(\cob{1}M)(u,v) + (\cob{1}M)(u + v, w) = (\cob{1}M)(u, v + w) + (\cob{1}M)(v,w)$; the variant here follows from the simple change of variables $u = x$, $v = y$, $w = t - y$.}
\begin{equation}\label{d1d2} (\cob{1}M)(x,y) + (\cob{1}M)(x+y, t-y) = (\cob{1}M)(x, t) + (\cob{1}M)(y, t - y).\end{equation} This identity is part of group cohomology, and can easily be verified directly.

Set $E(x,y) := (\cob{1}M)(x,y) - J(x,y)$. Let $t \in G$ be arbitrary. From the cocycle identity \eqref{d1d2} and routine manipulation, we get that 
\begin{equation}\label{jj} J(x,y) - J(x, t) = (\cob{1}M)(y, t - y) - (\cob{1}M)(x + y, t - y) - E(x, y) + E(x, t).\end{equation}
Now from two applications of \eqref{step1-j} and two instances of \eqref{step1-symmed} (and since $M$ takes values in $\Sym_n(\F_p)$) we have
\[ E(x, y) \in \Spn{U_y}{U_{x+y}},\]
\[ E(x, t) \in \Spn{U_{t}}{U_{x + t}},\]
\[ (\cob{1}M)(y, t - y) \in \Spn{U_y + U_{t}}{U_{y - t}},\]
\[ (\cob{1}M)(x + y, t - y) \in \Spn{U_{t - y}}{U_{x+y} + U_{x + t}}.\] 
From these and \eqref{jj}, we see that 
\[ J(x,y) - J(x, t) \in \Spn{U_y + U_{t} + U_{t - y}}{U_{x + y} + U_{x + t} + U_{t - y}}.\]  We also have \[ J(x, y) - J(x, t) \in U_x \otimes U_x.\] 
By \eqref{spn-lemma-3} we obtain 
\[ J(x, y) - J(x, t) \in \Spn{U_x \cap (U_y + U_{t} + U_{t - y})}{U_x \cap (U_{x + y} + U_{x + t} + U_{t - y})}.\] By the false statement, we obtain a subspace $V_0 \le G$, $\dim V_0 \ll r$, such that 
\begin{equation} J(x, y) - J(x, t) \in \Spn{V_0}{V_0}.\end{equation} Taking $F(x) := J(x, t)$, this (up to the need to quotient by $V_0$) is Step 2, which (essentially) solves Problem \ref{prob41}.\vspace*{10pt}

\emph{Step \ref{step:3}, Outline.} Finally we move from Problem \ref{prob41} to Proposition \ref{rank-cohomo}. Assume for the sake of exposition that the $F$ we found in Step~\ref{step:2} satisfies $F(-x)=-F(x)$. Subtracting off $F(y) \in U_y \otimes U_y$ and $F(z) \in U_{z} \otimes U_{z}$ (where $z = -x - y$),  we have
\[ 
(\cob{1}(M- F))(x,y)  \in \Spn{U_y}{U_z}.  
\] 
By the $S_3$-symmetry of the left-hand side, it follows that 
\begin{equation}\label{by-symmetry}
(\cob{1}(M- F))(x,y)  \in \Spn{U_{h_1}}{U_{h_2}}  
\end{equation} 
for any permutation $(h_1,h_2,h_3)$ of $(x,y,z)$.

Apply the False Statement to locate a subspace $V \le G$, $\dim V \ll r$, containing all pairwise intersections $U_g \cap U_{g'}$, $g, g' \in G$. We claim that 
\begin{equation}\label{cob-m-v} (\cob{1}(M - F))(x,y) \in \Spn{V}{V}.\end{equation} This follows from four instances of \eqref{by-symmetry} and the inclusions
\begin{align*} \Spn{V}{V} & \supseteq \Spn{V}{U_y \cap U_z} = \Spn{V}{U_y} \cap \Spn{V}{U_z}\\
& \supseteq \Spn{U_x \cap U_z}{U_y} \cap \Spn{U_x \cap U_y}{U_z} \\ & = \Spn{U_x}{U_y}  \cap \Spn{U_z}{U_y} \cap \Spn{U_x}{U_z}\cap \Spn{U_y}{U_z}.\end{align*}
Reducing matrices to lie in $(G/V) \otimes (G/V)$, which can be identified with $\Mat_n(\mathbf{F}_p)/\Spn{V}{V}$, \eqref{cob-m-v} implies that 
\begin{equation}\label{eq4100} (\cob{1}(M - F))(x,y) \equiv 0 \md{\Spn{V}{V}} \end{equation} for all $x, y$. This implies the existence of a linear map $\tilde M: G \rightarrow \Mat_n(\F_p)$ such that $\tilde M(x) - M(x) + F(x) \in \Spn{V}{V}$, which implies that $\rk(\tilde M(x) - M(x)) \ll r$, which is the sought-after conclusion of Proposition \ref{rank-cohomo}.\vspace*{10pt}

This completes our sketch proof of Proposition \ref{rank-cohomo} in the case $A = G$, $\delta = 1$.

\subsection*{Outline of the rest of the paper} We conclude with some remarks on the actual setting of Proposition \ref{rank-cohomo}, which can also serve as an outline of the rest of the paper. Mostly, the difficulty is in finding `enough configurations' to make a technical variant of the above sketch work, and in dealing with the fact that the False Statement must be replaced by Proposition \ref{prop:subspaces}. 

On the first issue, the main point is to find many elements of $A$ (or, more accurately, a set $A'$ related to $A$) for which we may apply \eqref{d1d2}. This issue is handled in Section \ref{creating-cocycles} below, which has a motivating discussion of the issue. With appropriate configurations found, the detailed version of Step 1 is handled in Section \ref{low-rank-cobdy}, with Steps 2 and 3 dealt with in Section \ref{sec7}.

At the end of the analysis we will not attain the statement \eqref{cohomo-equiv}, but rather a weaker statement of the form
\begin{equation}\label{cohomo-equiv-sometimes} 
(M - F)(x)+(M - F)(y)+(M - F)(-x-y) = 0 \quad \mbox{for a proportion $\alpha$ of all $(x,y) \in G^2$}.\end{equation}
To proceed from \eqref{cohomo-equiv-sometimes} to Proposition \ref{rank-cohomo}, we use a simple consequence of the first form of PFR (Proposition \ref{PFR} (1)) to extract a genuine affine-linear map $\tilde M$ agreeing with $M - F$ on a set of positive density.

\section{Finding configurations of triples}\label{creating-cocycles}

Suppose now that we have a set $A$ as in Proposition
\ref{rank-cohomo}, that is to say for at least $\delta |G|^2$ pairs
$(x, y) \in G^2$ with $x, y, -x - y \in A$, we have $\rk((\cob{1}M)(x,y)) \le r$.
We want to pass to a subset $A' \subseteq A-A$
containing many configurations. The configurations we require are
specific (coming from future applications of the cocycle identity
\eqref{d1d2}), but it turns out to be no harder to prove a more general
result, which we state below as Lemma~\ref{lem52-gen}.

Recall from the sketch that, at the very least, we will need to apply the $2$-cocycle
identity \begin{equation}\label{m-dash-cocycle} 
(\cob{1}M')(x,y) + (\cob{1}M')(x+y, t-y) = (\cob{1}M')(x, t) + (\cob{1}M')(y, t - y),
\end{equation}
where $M'$
is a function closely related to $M$ and defined on a dense set $A'$ where $\rk((\cob{1}M')(x,y))$ is small for a positive proportion of
pairs $(x,y)$ for which $x,y,x+y\in A'$. To do this we need that $A'$ contains many configurations of
the form
\begin{equation}\label{six-elements}
  x, \, y, \, x+y, \, t,\, t+x,\, t-y
\end{equation}
and, for many such configurations, all four coboundaries in \eqref{m-dash-cocycle} have small rank.

To motivate how we go about finding suitable $A'$ and $M'$, suppose that we had $r=0$ in the assumptions of Proposition~\ref{rank-cohomo}, meaning that $(\cob{1}M)(x,y)=0$ and $x,y,x+y\in A$ for at least a $\delta$-proportion of pairs $(x,y)\in G^2$. We could then apply PFR (which would, in fact, just give the conclusion of the proposition in this case), yielding a subset $B\subseteq A$ of density $\gg\delta^{O(1)}$ in $G$ and an affine-linear map $\tilde{M}:G\to \Sym_n(\mathbf{F}_p)$ such that $M(x)=\tilde{M}(x)$ for all $x\in B$. Now set, for any $h\in B-B$, $M'(h):=\partial_hM(x)$, where $x\in B\cap(B - h)$ is chosen arbitrarily. Given $b_1,b_2,b_3,b_4 \in B$, 
set
\begin{equation*}
    x=b_1-b_2,\qquad y=b_2-b_3,\qquad\text{and}\qquad t=b_2-b_4,
\end{equation*}
and observe that the six elements \eqref{six-elements} all lie in $B - B$. Moreover, $M'$ is the restriction of a linear map to $B - B$, and so the four coboundaries appearing in \eqref{m-dash-cocycle} all vanish. Thus, in this case, $M'$ and $A' := B - B$ have many of the properties we desire. This motivates one of the key ideas in the proof of Lemma \ref{lem52-gen} below, which is to consider random derivatives of $M$.

When $r\geq 1$, we cannot apply PFR immediately, but can instead note that
  \begin{equation*}
    \E_{w\in G}1_{(\cob{1}M)(x,y) \cdot w=0}\geq p^{-r}
  \end{equation*}
  whenever $\rk((\cob{1}M)(x,y))\leq r$, which allows us to apply PFR to the map $x\mapsto M(x) \cdot w$ for many values of $w$. This is the starting point of the proof of Lemma~\ref{lem52-gen}, which we now state.

\begin{lemma}\label{lem52-gen}
  Let $A\subseteq G$ be symmetric and let $M:A\to\Sym_n(\mathbf{F}_p)$ be a map. Suppose that $\rk ((\cob{1}M)(x,y))\leq r$ for at least $\delta |G|^2$ pairs $(x,y)$ with $x,y,x+y\in A$. Let
  $L_1,\dots,L_m:G^k\to G$ be linear forms with coefficients in
  $\mathbf{F}_p$. Then, there exist $A'\subseteq A-A$ symmetric,
  $M':A'\to\Sym_n(\mathbf{F}_p)$, and parameters $\delta'$ and $r'$
  satisfying $\delta'\gg\delta^{O_m(1)}p^{-O_m(r)}$ and
  $r'\ll_m r+\log(2/\delta)$, such that
  \begin{enumerate}
  \item[\textup{(1)}] $M'(-x)=-M'(x)$ for all $x\in A'$;
  \item[\textup{(2)}] for at least a $\delta'$-proportion of all
    $\mathbf{x}\in G^k$, we have $L_i(\mathbf{x})\in A'$ for every
    $i\in[m]$ and
    \begin{equation*}
      \rk\Big(\sum_{i=1}^mb_iM'(L_i(\mathbf{x}))\Big)\leq r'
    \end{equation*}
    for every $m$-tuple $(b_1,\dots,b_m)\in\mathbf{F}_p^m$ for which
    $\sum_{i=1}^mb_iL_i=0$; and
  \item[\textup{(3)}] for every $h\in A'$, for at least a $\delta'$-proportion of $x\in G$ we have $x,x+h\in A$ and
    \begin{equation*}
      \rk\big(\partial_hM(x)-M'(h)\big)\leq r'.
    \end{equation*}
  \end{enumerate}
\end{lemma}

We will require the following simple lemma, whose proof is just an
application of the Cauchy--Schwarz inequality, in the proof of Lemma
\ref{lem52-gen}.

\begin{lemma}\label{lem54}
  Let $B \subseteq G$ be a set of density $\beta$ and suppose that
  $L_1,\dots, L_m : G^k \rightarrow G$ are linear forms with
  coefficients in $\mathbf{F}_p$. Then,
  \begin{equation*}
    \E_{\mathbf{x}\in G^k}\E_{z_1,\dots,z_m\in G}\prod_{i=1}^m1_{B}(z_i)1_{B}(z_i+L_i(\mathbf{x}))\geq\beta^{2m}.
  \end{equation*}
\end{lemma}
\begin{proof}
  For $\mathbf{u} \in G^k$ and $\mathbf{z} \in G^m$, define $F(\mathbf{u}, \mathbf{z}) := \prod_{i = 1}^m 1_B(z_i + L_i(\mathbf{u}))$.
For each fixed $\mathbf{u}\in G^k$ we clearly have $\E_{\mathbf{z}\in G^m} F(\mathbf{u}, \mathbf{z}) = \beta^m$. The Cauchy--Schwarz inequality then gives
\[
  \beta^{2m} \le \E_{\mathbf{z}\in G^m} \big( \E_{\mathbf{u}\in G^k} F(\mathbf{u}, \mathbf{z})\big)^2 = \E_{\mathbf{u},\mathbf{u}'\in G^k} \E_{\mathbf{z}\in G^m}\prod_{i = 1}^m 1_B(z_i + L_i(\mathbf{u})) 1_B(z_i + L_i(\mathbf{u}')).
\]
The desired inequality now follows by making the change of variables
$z_i \mapsto z_i - L_i(\mathbf{u})$, using the linearity of the $L_i$,
and setting $\mathbf{x} = \mathbf{u}' - \mathbf{u}$.
\end{proof}

Now we can prove Lemma~\ref{lem52-gen}.

\begin{proof}[Proof of Lemma \ref{lem52-gen}]
 By hypothesis,
  \begin{equation*}
    \E_{x,y\in G}\E_{w\in G}1_A(x)1_A(y)1_A(x+y)1_{(\cob{1}M)(x,y)w=0}\geq \delta p^{-r}.
  \end{equation*}
  Swapping the order of averaging above and setting
  \begin{equation*}
    \delta_w:= \P_{x,y}\big(x,y,x+y\in A,\ M(x+y) \cdot w=M(x) \cdot w+M(y) \cdot w\big)
  \end{equation*}
  for all $w\in G$, this says that $\E_{w\in G}\delta_w\geq \delta p^{-r}$. Now, we
  apply PFR (Proposition~\ref{PFR} (1)) for each $w\in G$ for which $\delta_w>0$ to obtain a
  subset $A'_w\subseteq A$ of density $\gg \delta_w^{O(1)}$ in $G$,
  and an affine-linear map $\phi_w:G\to G$ such that $M(x)\cdot w=\phi_w(x)$ for
  all $x\in A'_w$. When $\delta_w=0$, we simply set $A_w'=\emptyset$
  and $\phi_w\equiv 0$. Denote by $\dot{\phi}_w(h) := \phi_w(h) - \phi_w(0)$ the linear part of $\phi_w$. We
  further have that
  \begin{equation*}
    (M(x)-M(x+h)) \cdot w=\phi_w(x)-\phi_w(x+h)= -\dot{\phi}_w(h)
  \end{equation*}
   whenever $x,x+h\in A_w'$.

  Choose a set $G^+ \subseteq G \setminus \{0\}$ containing exactly one element from each pair $\{-h,h\}$. 
 For each $h \in G^+$, choose a uniform random element $z_h \in G$, with these choices being independent for different $h$. Define  
 the random map
  $M_0:G\to\Sym_n(\mathbf{F}_p)$ by
\begin{equation*}
    M_0(h) := \begin{cases}
         M(z_h) - M(z_h + h) & z_h, z_h + h \in A,\\ 0 & \mbox{otherwise}
    \end{cases}.
\end{equation*}
Additionally set $M_0(-h) = -M_0(h)$ and $M_0(0)= 0$, and define $A_0$ to be the random set
  \begin{equation*}
    A_0:=\{0\}\cup\bigcup_{\substack{h \in G^+ \\ z_h, z_h +h \in A}} \{h, -h\}.
  \end{equation*}
Clearly, $A_0$ is symmetric and contained in $A - A$; this is the point of defining $M_0$ as above.

For each nonzero $h \in G$, let $\hat{h} \in G^+$ be the representative of $\{-h,h\}$ in $G^+$. Set $\hat{0} = 0$ and choose a uniform random variable $z_0$ taking values in $G$ independently of the $z_{h}$'s with $h\neq 0$.
 Now, temporarily fix $\mathbf{x}\in G^k$, and consider the
  differencing parameters
  \begin{equation}\label{hi-params}
      h_1=L_1(\mathbf{x}),\dots,h_m=L_m(\mathbf{x}).
  \end{equation}
  We will compare,
  for each $i\in[m]$, $M_0(h_i)$ with $\partial_{h_i}M(u_i)$ for
  uniformly random $u_i\in G$ by comparing the values of $M_0(h_i) \cdot w$
  with $\partial_{h_i}M(u_i) \cdot w$ on average over $w\in G$; if they agree
  sufficiently often, then this will give a bound on the rank of
  $M_0(h_i)-\partial_{h_i}M(u_i)$ a positive proportion of the
  time. Temporarily also fixing $w\in G$, we have that
  \begin{equation*}
    \P_{z_{\hat{h}}}\big(z_{\hat{h}},z_{\hat{h}}+\hat{h}\in A'_w\big)=\P_{z}(z,z+h\in A'_w)
  \end{equation*}
  for any fixed $h\in G\setminus\{0\}$, using here that $\P_z(z, z + h \in E) = \P_z (z, z - h \in E)$ for any set $E$.
  From this, we deduce that
  \begin{equation*}
    \P_{\mathbf{z}}\big(z_{\hat{h}_i},z_{\hat{h}_i}+\hat{h}_i\in A'_w\text{ for }i\in[m]\big)\geq \prod_{i=1}^m\P_z(z,z+h_i\in A'_w).
  \end{equation*}
  In this deduction we used that the $z_{\hat{h}}$ are chosen independently for distinct $\hat{h}$ and that
  $\P_{\mathbf{z}}(z_{\hat{h}},z_{\hat{h}}+\hat{h}\in A'_w)\in[0,1]$; this means that if
  $\hat{h}_i=\hat{h}_j$ for $i\neq j$, then we can simply use that
  $\P_{\mathbf{z}}(z_{\hat{h}},z_{\hat{h}}+ \hat{h}\in A'_w)^2\leq
  \P_{\mathbf{z}}(z_{\hat{h}},z_{\hat{h}}+h\in A'_w)$. 
  We also have
  \begin{equation*}
    \P_{\mathbf{u}}(u_i,u_i+h_i\in A'_w\text{ for }i\in[m])=\prod_{i=1}^m\P_z(z,z+h_i\in A'_w).
  \end{equation*}
  Thus, since the choices of the $z_{\hat{h}}$'s and $\mathbf{u}\in G^m$ are independent, we have
  \begin{equation}\label{eq:problower}
    \P_{\mathbf{z},\mathbf{u}}\big(z_{\hat{h}_i},z_{\hat{h}_i}+\hat{h}_i,u_i,u_i+h_i\in A'_w\text{ for }i\in[m]\big)\geq\prod_{i=1}^m\P_z(z,z+h_i\in A'_w)^2.
  \end{equation}
 The right-hand side here equals
  \begin{equation*}
    \Big(\prod_{i=1}^m\E_{z\in G}1_{A'_w}(z)1_{A'_w}(z+h_i)\Big)^2.
  \end{equation*}
  Recall that $h_1,\dots, h_m$ are given by \eqref{hi-params}. Averaging over $\mathbf{x}\in G^k$ and expanding the
  square, we get
  \begin{equation*}
    \E_{\mathbf{x}\in G^k}\E_{z_1,z_1',\dots,z_m,z_m'\in G}\prod_{i=1}^m1_{A'_w}(z_i)1_{A'_w}(z_i')1_{A'_w}\big(z_i+L_i(\mathbf{x})\big)1_{A'_w}\big(z_i'+L_i(\mathbf{x})\big),
  \end{equation*}
  which is exactly the sort of average to which Lemma~\ref{lem54}
  applies. 
  
  Indeed, it follows from~\eqref{eq:problower} and Lemma~\ref{lem54} that
  \begin{equation}\label{eq:wxavg}
    \E_{w\in G}\E_{\mathbf{x}\in G^k}\P_{\mathbf{z},\mathbf{u}}\big(z_{\hat{h}_i},z_{\hat{h}_i}+\hat{h}_i,u_i,u_i+h_i\in A'_w\text{ for }i\in[m]\big)\geq \E_{w\in G}\Big(\frac{|A'_w|}{|G|}\Big)^{4m}.
  \end{equation}

  Now, whenever $z_{\hat{h}_i},z_{\hat{h}_i}+\hat{h}_i,u_i,u_i+h_i\in A'_w$, we have
  \begin{equation*}
    \partial_{h_i}M(u_i) \cdot w=(M(u_i)-M(u_i+h_i)) \cdot w= -\dot{\phi}_w(h_i)
  \end{equation*}
  and likewise that
  \begin{equation*}
    M_0(h_i) \cdot w=\pm \big( M(z_{\hat{h}_i})-M(z_{\hat{h}_i}+\hat{h}_i)\big) \cdot w=\mp \dot{\phi}_w(\hat{h}_i) = -\dot{\phi}_w(h_i),
  \end{equation*}
  where we choose the plus sign if $\hat{h}_i = h_i$ and the minus sign otherwise.
 Thus $\partial_{h_i}M(u_i) \cdot w=M_0(h_i) \cdot w$. Letting
  $b_1,\dots,b_m\in\mathbf{F}_p$ be such that
  $\sum_{i=1}^mb_iL_i\equiv 0$, we then also certainly have
  \begin{equation}\label{eq:kernelidentity}
    \Big(\sum_{i=1}^mb_iM_0(h_i)\Big) \cdot w=\sum_{i=1}^mb_iM_0(h_i) \cdot w= -\sum_{i=1}^mb_i\dot\phi_w(h_i)=-\dot{\phi}_w\Big(\sum_{i=1}^mb_ih_i\Big)=-\dot{\phi}_w(0)=0
  \end{equation}
  whenever $z_{\hat{h}_i},z_{\hat{h}_i}+\hat{h}_i\in A'_w$ for all $i\in[m]$,
  by the linearity of $\dot\phi_w$.
  
  Recall once again that $h_i=L_i(\mathbf{x})$ for
  each $i\in[m]$. Define $V(\mathbf{x},\mathbf{u})$ to be the random subset
  \begin{equation*}
    V(\mathbf{x},\mathbf{u}):=\bigcap_{i=1}^m\ker\big(\partial_{h_i}M(u_i)-M_0(L_i(\mathbf{x}))\big)\cap\bigcap_{\substack{(b_1,\dots,b_m)\in\mathbf{F}_p^m \\ \sum_{i=1}^mb_iL_i\equiv 0}}\ker\sum_{i=1}^mb_iM_0(L_i(\mathbf{x}))
  \end{equation*}
  when $h_1,\dots,h_m\in A_0$ and $u_i,u_i+h_i\in A$, and $V(\mathbf{x},\mathbf{u})=\emptyset$
  otherwise. We thus have, for each fixed $\mathbf{x}\in G^k$, $\mathbf{u}\in G^m$, and choice of the $z_{\hat{h}}$'s that
  
  \begin{equation*}
  \frac{|V(\mathbf{x},\mathbf{u})|}{|G|} \ge \P_{w}\big(z_{\hat{h}_i},z_{\hat{h}_i}+\hat{h}_i,u_i,u_i+h_i\in A'_w\text{ for
  }i\in[m]\big).   
  \end{equation*}
  The upshot is that~\eqref{eq:wxavg} implies
  \begin{equation*}
    \E_{\mathbf{z}}\E_{\mathbf{x}\in G^k}\E_{\mathbf{u}\in G^m}\frac{|V(\mathbf{x},\mathbf{u})|}{|G|}\geq \E_{w\in G}\Big(\frac{|A'_w|}{|G|}\Big)^{4m}.
  \end{equation*}
 By the pigeonhole principle, there exists a choice of the $z_{h}$'s, and thus of $M_0$ and
  $A_0$, for which
  \begin{equation}\label{eq:kernellower}
    \E_{\mathbf{x}\in G^k}\E_{\mathbf{u}\in G^m}\frac{|V(\mathbf{x},\mathbf{u})|}{|G|}\geq \E_{w\in G}\Big(\frac{|A'_w|}{|G|}\Big)^{4m}.
  \end{equation}
  We fix these choices for the rest of the proof.
  Note that largeness of $|V(\mathbf{x},\mathbf{u})|$ will (roughly)
  imply the desired conclusions (2) and (3) of the lemma, so ensuring
  this will be our remaining task. By Jensen's
  inequality,
  \begin{equation*}
    \delta' := \tfrac{1}{4}\E_{w\in G}\Big(\frac{|A'_w|}{|G|}\Big)^{4m}\gg \E_{w\in G}\delta_w^{O(m)}\geq (\E_{w\in G}\delta_w)^{O(m)}\geq \delta^{O(m)} p^{-O_m(r)}.
  \end{equation*}
  By Markov's inequality applied to \eqref{eq:kernellower}, we have that
  $|V(\mathbf{x},\mathbf{u})| \geq 2\delta'|G|$ for at least a
  $2\delta'$-proportion of pairs $(\mathbf{x},\mathbf{u})\in
  G^{k+m}$. For such pairs, we then obviously have
  \begin{equation*}
    \codim{V(\mathbf{x},\mathbf{u})}\leq\log_p(1/2\delta')\leq r',
  \end{equation*}
  where we take $r':=\lceil \log_p(1/2\delta')\rceil$.  From the definition of $V(\mathbf{x},\mathbf{u})$ we have
  \begin{equation*}
    \rk(\partial_{h_i}M(u_i)-M_0(h_i))\leq r'
  \end{equation*}
  for all $i\in[m]$ and 
  \begin{equation*}
    \rk\Big(\sum_{i=1}^mb_iM_0(L_i(\mathbf{x}))\Big)\leq r'
  \end{equation*}
  whenever $\sum_{i=1}^mb_iL_i\equiv 0$.

  Now, we set
  \begin{equation*}
    A':=\big\{h\in A_0:\P_z\big(z,z+h\in A,\ \rk(\partial_hM(z)-M_0(h))\leq r'\big)\geq\delta'\big\}.
  \end{equation*}
  For a randomly chosen $(\mathbf{x},\mathbf{u})$, denote by $E$ the event that $|V(\mathbf{x},\mathbf{u})| \ge 2\delta' |G|$, and $E'$ the event that $h_i\in A'$ for all $i\in[m]$. Thus we have shown that 
  \begin{equation}\label{xue-lower}\P_{\mathbf{x},\mathbf{u}}(E) \ge 2 \delta'.\end{equation}
  
  We claim that 
  \begin{equation}\label{ee-claim} \P_{\mathbf{x},\mathbf{u}}(E \cap E') \ge \delta'. \end{equation}
   Fix $\mathbf{x} \in G^k$ for which $E'$ does not hold, and choose $i \in \{1,\dots, m\}$ such that $h_i=L_i(\mathbf{x})\notin A'$. If $h_i\notin A_0$, then by the definition of the
  random subset $V(\mathbf{x},\mathbf{u})$, we must have $V(\mathbf{x},\mathbf{u}) =\emptyset$ for every possible
  choice of $\mathbf{u}\in G^m$, so $E$ cannot hold. Suppose instead that $h_i \in A_0 \setminus A'$. For any choice of $\mathbf{u}$ for which $E$ holds, we must have $u_i, u_i + h_i \in A$ and 
  \begin{equation*}
    \rk{(\partial_{h_i}M(u_i)-M_0(h_i))}\leq r';
  \end{equation*}
  however, since $h_i\notin A'$, the above inequality can only hold
  for at most a $\delta'$-proportion of $\mathbf{u}\in G^m$. It follows easily from this that $\P_{\mathbf{x},\mathbf{u}}(E \cap (E')^c) \le \delta'$, and so the claim \eqref{ee-claim} follows from \eqref{xue-lower}.
  
 Note also that $A'$ is symmetric, since
  \begin{equation*}
    \partial_{-h}M(z)-M_0(-h)=M(z)-M(z-h)+M_0(h)=-\big( \partial_hM(z-h)-M_0(h)\big)
  \end{equation*}
  and, by making the change of variables $z\mapsto z-h$,
  \begin{align*}
   \P_z(z,z+h\in A,\ &\rk(\partial_hM(z)-M_0(h))\leq r') \\ &=\P_z(z-h,z\in A,\ \rk(\partial_hM(z-h)-M_0(h))\leq r')
  \end{align*}
  for all $h\in G$. Finally, setting $M':= M_0|_{A'}$ and recalling that
  $A'\subseteq A_0\subseteq A-A$, the proof of the lemma is complete.
\end{proof}

As mentioned in the sketch at the beginning of this section, we will only need Lemma \ref{lem52-gen} for a specific collection of linear forms $G^3\to G$. Namely, we will take 
\begin{equation*}
    a,\ b,\ c,\ -a,\ -b,\ -c,\ t,\ t+a,\ t+b,\ t+c,\ t-a,\ t-b,\text{ and } t-c,
\end{equation*}
where $c=-a-b$, so that the above is a collection of forms in the three variables $a,b,$ and $t$.

Now, let $A', M',\delta',r'$ be the output of Lemma~\ref{lem52-gen} applied with the above collection of forms. Suppose that, using conclusions (1) and (2) of the lemma, we could show that there exists 
an affine-linear map $x \mapsto \tilde M'(x)$ such that 
\[ \rk(M'(x) - \tilde M'(x)) \ll r' + \log(2/\delta')\]
for all $x$ in a subset $A'' \subseteq A'$ of size $\gg (\delta')^{O(1)} p^{n - O(r')} \gg \delta^{O(1)} p^{n - O(r)}$. We show how Proposition \ref{rank-cohomo} follows from conclusion (3) of Lemma~\ref{lem52-gen}.

For all $h\in A''$, we have that $\rk{(\partial_hM(x)-M'(h))}\leq r'$ and $x,x+h\in A$ for at least a $\delta'$-proportion of $x\in G$. For each such $x$ and $h$, we would then have
\begin{equation*}
    \rk{(\partial_hM(x)-\tilde{M}'(h))}\ll r' + \log(2/\delta')
\end{equation*}
by the subadditivity of rank. Thus, there are at least $\delta'|G||A''|$ pairs $(x,h)\in G\times A''$ for which the above inequality holds. Applying the pigeonhole principle to fix $x$ now yields a subset $A'''\subseteq A''$ of size at least $\delta'|A''|$ such that $h\in A-x$ and
\begin{equation*}
\rk{(\partial_hM(x)-\tilde{M}'(h))}\ll r' + \log(2/\delta')
\end{equation*}
for all $h\in A'''$. Now define $\tilde{M}(y):=M(x)-\tilde{M}'(y-x)$ for all $y\in G$, so that $\tilde{M}$ is also affine-linear. Then, for any $h\in A'''$, we have
\begin{equation*}
    M(x+h)-\tilde{M}(x+h)=M(x+h)-M(x)+\tilde{M}'(h)=\tilde{M}'(h)-\partial_hM(x),
\end{equation*}
which has rank $\ll r'+\log(2/\delta')$. Since $|x+A'''|=|A'''|\geq \delta'|A''|$, recalling the bounds on $\delta'$ and $r'$ supplied by Lemma~\ref{lem52-gen} then yields Proposition~\ref{rank-cohomo}.

Here, now, is a self-contained statement of what we have left to show to prove Proposition~\ref{rank-cohomo}.
\begin{proposition}\label{prop53} Suppose we have a symmetric set $A \subseteq G$ and a map $M : A \rightarrow \Sym_n(\F_p)$ such that the following hold.
\begin{enumerate}
\item[\textup{(1)}] $M(-x) = -M(x)$ for all $x\in A$.
\item[\textup{(2)}] There is a set $\Omega \subseteq G^3$, $|\Omega| \gg \delta|G|^3$, such that the following is true. For each $(a,b,t) \in \Omega$, all the elements $(u,v)$ of the set 
\begin{equation}\label{cocycle-pairs} \mathscr{P}(a,b,t) := \bigcup_{\substack{(x,y) = (a,b)^{\sigma} \\ \sigma \in S_3}} \{ (x,y), (x, t), (y, t - y), (x + y, t - y)\}\end{equation} have $u,v,u+v\in A$. Moreover, if $(a,b,t) \in \Omega$ then $((a,b)^{\sigma}, t) \in \Omega$ for any $\sigma \in S_3$.
\item[\textup{(3)}] For all of the 24 pairs $(u,v) \in \mathscr{P}(a,b,t)$ \textup{(}in fact there are only at most $18$ distinct pairs\textup{)} featuring above, $\rk(\cob{1}M(u,v)) \ll r + \log(2/\delta)$.
\end{enumerate}
Then there is a subset $A' \subseteq A$, $|A'| \gg \delta^{O(1)} p^{-O(r)} |G|$, and an affine linear map $\tilde M : G \rightarrow \Mat_n(\F_p)$, such that $\rk(M(x) - \tilde M(x)) \ll r + \log(2/\delta)$ for $x \in A'$.
\end{proposition}
\begin{remark}
The sets of pairs in \eqref{cocycle-pairs} give 6 instances of the cocycle identity \eqref{d1d2}, one for each permutation $\sigma$.   
\end{remark}

Proving this result (following Steps \ref{step:1}, \ref{step:2}, and \ref{step:3} of the outline in Section \ref{overview-sec}) is the task for the rest of the paper.

\section{Low rank coboundaries}\label{low-rank-cobdy}

In this section, we provide rigorous versions of Step \ref{step:1} in the sketch in Section \ref{overview-sec}. The following (slightly technical) statement is the main proposition. It is specifically designed to apply to the setup in Proposition \ref{prop53}.

Throughout this section and the next, we will say that a set $H \subseteq G^2$ is \emph{invariant} if $(x,y) \in H$ implies that $(x,y)^{\sigma} \in H$ for all $\sigma \in S_3$. We say that a set $\Omega \subseteq G^3$ is invariant if each fibre $\{(a,b) \in G^2 : (a,b,t) \in \Omega\}$ is invariant.

\begin{proposition}\label{sec-6-main}
Suppose we have a symmetric set $A \subseteq G$ and a map $M : A \rightarrow \Sym_n(\F_p)$ such that $M(-x) = -M(x)$ for all $x$. Suppose that there is an invariant set $\Omega \subseteq G^3$, $|\Omega| \ge \delta |G|^3$, such that the following is true: For each $(a,b,t) \in \Omega$, all elements appearing in the set of pairs $\mathscr{P}(a,b,t)$ lie in $A$; moreover, for every $(x,y) \in \mathscr{P}(a,b,t)$, $x,y,x+y\in A$ and $\rk (\cob{1}M)(x,y)  \le r$.

Then there is an invariant set $\Omega' \subseteq \Omega$, $|\Omega'| \gg\delta^{O(1)}p^{-O(r)} |G|^3$, subspaces $(U_g)_{g \in G}$ with $U_{-g} = U_g$ and $\dim U_g \ll r + \log(2/\delta)$, and an invariant set $H \subseteq G^2$ of size $\gg\delta^{O(1)}p^{-O(r)} |G|^2$, such that the following hold:
\begin{enumerate} \item[\textup{(1)}] if $(x,y) \in H$ then $x, y, -x-y \in A$ and
\begin{equation}\label{eq721} (\cob{1}M)(x,y) \in \Spn{U_{h_1} + U_{h_2}}{U_{h_3}}\end{equation} for all permutations $(h_1, h_2, h_3)$ of $(x, y, -x-y)$;
\item[\textup{(2)}] If $(a,b,t) \in \Omega'$ then $\mathscr{P}(a,b,t) \subseteq H$;
\item[\textup{(3)}] If $(x,y) \in H$, we have \begin{equation}\label{muxuyuz} (\cob{1}M)(x,y) \in  (U_x \otimes U_x) + \Spn{U_y}{U_{x+y}}. \end{equation} 
\end{enumerate}
\end{proposition}
\begin{remark}
The case $A = G$, $\delta = 1$, $\Omega = G^3$ corresponds to the sketch in Step~\ref{step:1} of Section~\ref{overview-sec}. Assuming the False Statement, we sketched an argument that one may take $H = G^2$. The arguments in this section follow that broad outline, with \eqref{eq721} corresponding to \eqref{step1-symmed} and \eqref{muxuyuz} to \eqref{step1-outcome}.
\end{remark}

The following result, which is the rigorous version of \eqref{step1-pre}, is self-contained.

\begin{lemma}\label{lem:simpler5.1}
 Let $r \ge 1$. Let $A\subset G$ be a symmetric set and $M : A \rightarrow \Sym_n(\F_p)$ be a map with $M(-x) = -M(x)$ for all $x \in A$. Suppose that there exists a subset
  $H\subseteq G^2$ of density $\gamma>0$ such that if $(x,y) \in H$ then $x, y, -x-y \in A$, and $\rk{(\cob{1}M)(x,y)}\leq r$. Then, there exist subspaces
  $(U_g)_{g \in G}$ with $U_{-g} = U_g$ and $\dim U_g \ll r$ for all $g\in G$ and a
  subset $H'\subseteq H$ of density $\gg \gamma^{O(1)}p^{-O(r)}$ in
  $G^2$ for which $(\cob{1}M)(x,y)\in \Spn{U_x + U_y}{U_{x+y}}$
  for all $(x,y)\in H'$.
\end{lemma}
\begin{proof} The argument mimics the sketch in Section \ref{overview-sec} rather closely.
If $M \in \Sym_n(\F_p)$, we denote by $\im M$ the image of $\F_p^n$ under the map $x \mapsto Mx$, or in other words the column span of $M$, which is also the row span since $M$ is symmetric.

We begin by splitting up the elements $(x,y)$ of $H$ depending on the
  value of $x+y$. For each $z\in G$, set
  $H_z:=\{x\in G:(x,-z-x) \in H\}$, so that $\sum_z |H_z| = |H|$.
  For $z\in G$ for which $H_z=\emptyset$, we will simply set $W_z$ to
  be the zero subspace, and when $H_z\neq\emptyset$, we will use
  Proposition \ref{prop:subspaces-tech} to find a suitable $W_z$.

Let $z\in G$ be such that $H_{z}\neq\emptyset$. We will define two
  random subspaces $X$ and $X'$ of $G$ as follows: choose $x$ and
  $x'$ independently and uniformly at random from $H_{z}$, and set $X := \im (\cob{1}M)(x,-z-x)$ and $X' := \im (\cob{1}M)(x',-z-x')$. By
  hypothesis, we always have that $\dim{X},\dim{X'}\leq r$. We now
  apply Proposition \ref{prop:subspaces-tech} with $\eps=1$, which
  produces a subspace $W_{z}$, $\dim W_z \ll r$, for which
  $\P(X \cap X' \subseteq W_{z}) \geq \delta$ for some
  $\delta\geq p^{-O(r)}$, i.e., for which
  \begin{equation*}
    \#\big\{(x,x')\in H_z^2:\im (\cob{1}M)(x,-z-x) \cap \im (\cob{1}M)(x',-z-x') \subseteq W_z\big\}\geq \delta|H_z|^2.
  \end{equation*}

  Noting that the above inequality trivially holds as well when
  $H_z=\emptyset$, it follows that the proportion of triples
  $(x,x',z)\in G^3$ for which $x,x'\in H_z$ and $\im (\cob{1}M)(x,-z-x) \cap \im (\cob{1}M)(x',-z-x')\subseteq W_z$
  is at least $\delta\gamma^2$ since, by the Cauchy--Schwarz
  inequality,
  \begin{equation*}
    \sum_{z\in G}|H_z|^2\geq\frac{1}{|G|}\Big(\sum_{z\in G}|H_z|\Big)^2=\gamma^2 |G|^3.
  \end{equation*}
  Making the change of variables $y=-z-x$ and $k=x'-x$, this says that
  the proportion of triples $(x,y,k)\in G^3$ for which
  $(x,y),(x+k,y-k)\in H$ and
  \begin{equation*}
    \im (\cob{1}M)(x,y) \cap \im (\cob{1}M)(x+k,y-k) \subseteq W_{-x-y}
  \end{equation*}
  is at least $\delta\gamma^2$. Thus, by the pigeonhole principle,
  there exist $k\in G$ and $H_k\subseteq H$ of density at least
  $\delta\gamma^2$ such that for all $(x,y)\in H_k$, $(x+k,y-k)\in H$
  and 
  \begin{equation}\label{cxykw}  \im (\cob{1}M)(x,y) \cap \im (\cob{1}M)(x+k,y-k) \subseteq W_{-x-y}.\end{equation}

Fix the above choice of $k$. Using that $M(-z) = - M(z)$ for all $z\in A$, a short calculation gives
 \begin{equation}\label{cxyk}   (\cob{1}M)(x,y) - (\cob{1}M)(x + k, y - k) =  \partial_k M(x) - \partial_k M(-y)\end{equation}
 for all $(x, y) \in H_k$. By the subadditivity of rank and the hypothesis that $\rk (\cob{1}M)(x, y) \le r$ for $(x, y) \in H$, it follows that 
 \begin{equation}\label{fxy-rk} \rk\big(\partial_k M (x)-\partial_k M (-y)\big)\leq 2r, \quad (x,y)\in H_k.\end{equation}
By the Cauchy--Schwarz inequality, 
\[ \sum_{x_0\in G}\#\{(x,y)\in H_k:(x_0,y)\in H_k\} = \sum_{y\in G}\#\{x\in G:(x,y)\in H_k\}^2 \ge \frac{|H_k|^2}{|G|} \ge \delta^2\gamma^4 |G|^3,
  \]
and so by the pigeonhole principle there exists $x_0\in G$ such that the set
\[
    H':=\{(x,y)\in H_k:(x_0,y)\in H_k\}
  \]
  has density at least $\delta^2\gamma^4$ in $G^2$. By the subadditivity of rank and two instances of \eqref{fxy-rk}, we have
  \[ \rk(\partial_k M (x) - \partial_k M (x_0)) \le 4r, \quad (x, y) \in H'.\]
Now, we define subspaces $V_g$ of $G$ for each $g\in G$ by
\[ 
V_g := \begin{cases}
    \im (\partial_k M (g) - \partial_k M (x_0)) & \mbox{if $g,g+k\in A$ and $\rk (\partial_k M (g) - \partial_k M (x_0)) \le 4r$}\\ 
    \{0\} & \mbox{otherwise}
\end{cases}.
\] 
Clearly $\dim{V_g}\leq 4r$ for all $g\in G$. Recalling
  the elementary fact that $(\im A^T)^\perp=\ker{A}$ for any
  $A\in\Mat_n(\mathbf{F}_p)$, we have that if $z\in (V_x+V_{-y})^\perp = V_x^{\perp} \cap V_{-y}^{\perp}$,
  then \[ (\partial_k M (x)-\partial_k M (x_0))z= (\partial_k M (-y)-\partial_k M (x_0))z=0,\] and so by \eqref{cxyk} we have $(\cob{1}M)(x,y)z=(\cob{1}M)(x+k,y-k)z$. By \eqref{cxykw}, we additionally have $(\cob{1}M)(x,y)z\in W_{-x-y}$. Since $z \in (V_x + V_{-y})^{\perp}$ was arbitrary, we have the inclusion
  \begin{equation*}
    (\cob{1}M)(x,y)(V_x+V_{-y})^\perp\subseteq W_{-x-y}.
  \end{equation*}
 The conclusion now follows using the implication (2) $\Rightarrow$ (1) in Lemma~\ref{lem:stray} and the fact that $(\cob{1}M)(x,y)$ is symmetric, upon defining
 \begin{equation*}
     U_g:=V_g+V_{-g}+W_g+W_{-g}
 \end{equation*}
 for all $g\in G$.
\end{proof}

In the outline, the symmetrised statement \eqref{step1-symmed} was an almost trivial consequence of the asymmetric statement \eqref{step1-pre}. A similar deduction can be made here via iterated applications of Lemma \ref{lem:simpler5.1}.

\begin{lemma}\label{lem:51-symmed}
 Let $r \ge 1$. Let $A\subset G$ be a symmetric set and $M:A\to\Sym_n(\mathbf{F}_p)$ be a map with $M(-x) = -M(x)$ for all $x\in A$. Suppose that there exists a subset
  $H\subseteq G^2$ of density $\gamma>0$ such that $\rk{(\cob{1}M)(x,y)}\leq r$ and $x,y,-x-y\in A$
  for all $(x,y)\in H$. Then, there exist subspaces
  $(U_g)_{g \in G}$ with $U_{-g} = U_g$ and $\dim U_g \ll r$ for all $g\in G$ and a
  subset $H'\subseteq H$ of density $\gg \gamma^{O(1)}p^{-O(r)}$ in
  $G^2$ for which $(\cob{1}M)(x,y)\in \Spn{U_{h_1} + U_{h_2}}{U_{h_3}}$
  for all $(x,y)\in H'$ and for all permutations $(h_1, h_2, h_3)$ of $(x, y, -x - y)$.
\end{lemma}
\begin{proof} Let $\sigma \in S_3$. Since $(\cob{1}M)(x,y)$ is invariant under the action of $S_3$, the conclusion of Lemma \ref{lem:simpler5.1} immediately implies that, for any fixed $\sigma$, we can locate $H^{(\sigma)} \subseteq H$ and subspaces $(U_g^{(\sigma)})_{g \in G}$ such that $(\cob{1}M)(x, y) \in \Spn{U_{h_1}^{(\sigma)} + U_{h_2}^{(\sigma)}}{U_{h_3}^{(\sigma)}}$ for all $(x, y) \in H^{(\sigma)}$, where $(h_1, h_2) = (x, y)^{\sigma}$. Now simply apply this six times successively, once for each $\sigma \in S_3$. Finally, take $H'$ to be the final subset after all six applications, and set $U_g := \sum_{\sigma \in S_3} U_g^{(\sigma)}$.
\end{proof}

Now we are ready to prove Proposition \ref{sec-6-main}. Assume the setup of that proposition.

We apply Lemma \ref{lem:51-symmed} iteratively, once for each of the $24$ pairs in $\mathscr{P}(a, b, t)$. Index the pairs in \eqref{cocycle-pairs} by $\sigma$ and position in the quadruple in \eqref{cocycle-pairs}. Thus, for example, the pair indexed by $(\sigma, 2)$ where $\sigma = (13)$ is $(-a-b, t)$. Fix an ordering on $S_3 \times [4]$, and for $i \in \{1,\dots, 24\}$ denote by $p_i(a,b,t)$ the $i$th pair. We will use the fact that each of the maps $p_i : G^3 \rightarrow G^2$ is surjective, which is easily checked (each is one of the maps $(x, y, t) \mapsto (x, y)$ or $(x,t)$ or $(y, t - y)$ or $(x + y, t - y)$, after writing $(x,y) = (a,b)^{\sigma}$).

We will inductively construct sets $\Omega= \Omega_0 \supseteq \Omega_1 \supseteq \dots \supseteq \Omega_{24}$, $|\Omega_i| \gg \delta^{O(1)} p^{-O(r)} |G|^3$, and subspaces $(U^{(i)}_g)_{g \in G}$ such that the stated result is true for all $(x,y) \in \{p_1(a,b,t),\dots, p_i(a,b,t)\}$, for all $(a,b,t) \in \Omega_{i}$. Set $U_g^{(0)}=\{0\}$ for all $g\in G$.

Given $\Omega_i$, we construct $\Omega_{i+1}$ as follows. Say that $(u,v) \in G^2$ is \textit{popular} if there are at least $\frac{|\Omega_i|}{2|G|^2}$ triples $(a,b,t)$ with $(a, b, t) \in \Omega_{i}$ and $p_{i+1}(a,b,t) = (u,v)$. There are at least $\frac{|\Omega_i|}{2|G|}$ popular values of $(u,v)$. Let $H$ be the set of such pairs. The conditions of Lemma \ref{lem:51-symmed} are satisfied by the assumptions on $\Omega$ in the statement of the proposition. Let $H'$ and subspaces $(U_g)_{g \in G}$ be as provided by Lemma \ref{lem:51-symmed}, and then include all triples $(a,b,t) \in \Omega_i$ with $p_{i+1}(a,b,t) \in H'$ in $\Omega_{i+1}$. Set $U_g^{(i+1)} := U_g^{(i)} + U_g$.

At the end of this process, take $\Omega' := \{ ((a,b)^{\sigma},t): (a,b, t) \in \Omega_{24}, \sigma \in S_3\}$, that is to say the smallest invariant subset of $G^3$ containing $\Omega_{24}$. Since $\Omega$ is invariant, $\Omega' \subseteq \Omega$. Rename $U^{(24)}_g$ to $U_g$.

 Let $H \subseteq G^2$ be the set of all pairs $(x,y) \in G^2$ with $x, y, -x-y \in A$ and for which 
\begin{equation}\label{cob-h1h2h3} (\cob{1}M)(x,y) \in \Spn{U_{h_1} + U_{h_2}}{U_{h_3}}\end{equation} for all permutations $(h_1, h_2, h_3)$ of $(x, y, -x-y)$. Then $H$ is invariant, and by construction we have items (1) and (2) of Proposition \ref{sec-6-main}. (For (2), this is true by construction if $(a,b,t) \in \Omega_{24}$, and then follows for $((a,b)^{\sigma}, t)$ since $\mathscr{P}(a,b,t) = \mathscr{P}((a,b)^{\sigma}, t)$.) For conclusion (3), suppose $(x,y) \in H$. By two instances of \eqref{eq721}, namely $(h_1, h_2, h_3) = (x, y, -x-y)$ and $(x, -x-y, y)$, we have
\[ (\cob{1}M)(x,y) \in \Spn{U_x + U_y}{U_{-x-y}} \cap \Spn{U_y}{U_x + U_{-x-y}}.\]
Then \eqref{spn-lemma-2} gives the stated result.

\section{Using the coboundaries}\label{sec7}

In this section we complete the proof of Proposition \ref{prop53} (and hence Proposition \ref{rank-cohomo}), by following Steps \ref{step:2} and \ref{step:3} of the outline. We first apply Proposition \ref{sec-6-main}, the main result of the last section. Let $\Omega'$, the subspaces $(U_g)_{g \in G}$, and the invariant set $H$ be as in that result, satisfying items (1), (2) and (3) there. 

For all $(x, y) \in H$, choose $J(x,y) \in U_x \otimes U_x$ so that 
\begin{equation}\label{cxy-jxy} (\cob{1}M)(x,y) - J(x,y) \in \Spn{U_y}{U_{x+ y}}.\end{equation} This is possible by \eqref{muxuyuz}. For $t \in G$, write $H_1(t)\subseteq H$ for the set of pairs $(a,b)$ such that $(a,b,t) \in \Omega'$. Since $\Omega'$ is invariant, so is $H_1(t)$. The following lemma closely follows Step \ref{step:2} of the outline.
\begin{lemma}\label{71lem}
Suppose that $(a,b) \in H_1(t)$. Then 
\[ J(a,b) - J(a,t) \in \Spn{W_{a,b,t}}{W'_{a,b,t}},\] where
\begin{equation}\label{wabt-def} W_{a,b,t} := U_a \cap (U_b + U_t + U_{t - b}), \quad W'_{a,b,t} := U_a \cap (U_{a + b} + U_{a + t} + U_{t - b}).\end{equation}
\end{lemma}
\begin{proof}
For $(x,y) \in H$ set $E(x,y) := (\cob{1}M)(x,y) - J(x,y)$. From the cocycle identity \eqref{d1d2}, we see after routine manipulation that 
\begin{equation}\label{eq:jj} J(a,b) - J(a, t) = (\cob{1}M)(b, t - b) - (\cob{1}M)(a+b, t - b) - E(a, b) + E(a, t).\end{equation}
Note that the four pairs $(a,b), (a, t), (b, t - b), (a + b, t - b)$ all lie in $H$, due to the fact that all these pairs lie in $\mathscr{P}(a,b,t)$ (defined in \eqref{cocycle-pairs}), which is contained in $H$.
Now from two applications of \eqref{cxy-jxy} and two instances of Proposition \ref{sec-6-main} (1), and the fact that $\cob{1}M$ takes values in $\Sym_n(\mathbf{F}_p)$, we have
\[ 
E(a, b) \in \Spn{U_b}{U_{a+b}},\quad E(a, t) \in \Spn{U_{t}}{U_{a + t}},
\]
\[ 
(\cob{1}M)(b, t - b) \in \Spn{U_b + U_{t}}{U_{b - t}}, \quad (\cob{1}M)(a+b, t - b) \in \Spn{U_{t - b}}{U_{a+b} + U_{a + t}}.
\] 
From these and \eqref{eq:jj}, we see that 
\[ J(a,b) - J(a, t) \in \Spn{U_b + U_t + U_{t - b}}{U_{a+b} + U_{a + t} + U_{t - b}}.\] We also have $J(a, b) - J(a, t) \in U_a \otimes U_a$. The desired conclusion then follows from \eqref{spn-lemma-3}.
\end{proof}

In our heuristic sketch (where we assumed the False Statement) we could find a subspace $V_0$ containing all $W_{a,b,t}, W'_{a,b,t}$. The following lemma shows how to do this rigorously, and simultaneously for all permutations $(a,b)^{\sigma}$, via repeated applications of Proposition \ref{prop:subspaces-tech}.

\begin{lemma}\label{lem72-a}
There is a subspace $V_0 \le G$, $\dim V_0 \ll r + \log(2/\delta)$, and an invariant set $\Omega'' \subseteq \Omega'$ with $|\Omega''| \gg \delta^{O(1)}p^{-O(r)} |G|^3$, such that the following is true. If $(a,b,t) \in \Omega''$, then $W_{x,y,t}, W'_{x,y,t} \subseteq V_0$ for all $(x,y) = (a,b)^{\sigma}$, $\sigma \in S_3$. 
\end{lemma}
\begin{proof}
First recall the definition \eqref{wabt-def} of the spaces $W_{a,b,t}, W'_{a,b,t}$. If $(a,b,t)$ is chosen uniformly at random from $G^3$ then $U_a$ and $U_b + U_t + U_{t - b}$, the two subspaces that intersect to give $W_{a,b,t}$, are independent. The same applies to $W'_{a,b,t}$, and also (for both $W$ and $W'$) with $(a,b)$ replaced by $(a,b)^{\sigma}$ for any $\sigma \in S_3$. We may therefore apply Proposition \ref{prop:subspaces-tech} twelve times successively (once for each combination of $\sigma \in S_3$ and $W$ or $W'$), obtaining a nested sequence $\Omega' = \Omega_0 \supseteq \Omega_1 \supseteq \cdots \supseteq \Omega_{12}$ of subsets of $G^3$ with $|\Omega_{12}| \gg \delta^{O(1)}p^{-O(r)} |G|^3$; here, in the $(i+1)$-st application, we take $\mathscr{E}$ in Proposition \ref{prop:subspaces-tech} to correspond to $\Omega_{i}$. Finally, take $V_0$ to be the sum of the twelve subspaces produced from these applications of Proposition \ref{prop:subspaces-tech}, and take $\Omega''$ to be the `invariant closure' of $\Omega_{12}$, that is to say the smallest invariant set containing $\Omega_{12}$.
\end{proof}

We will also require yet another equivalent form of PFR.
\begin{proposition}\label{prop:approxpoly}
    Let $m\in\mathbf{N}$. Suppose that $A\subset G$ and that $f:A\to\mathbf{F}_p^m$ is a map with the property that
    \begin{equation*}
        \P_{x,h_1,h_2\in G}\big(x,x+h_1,x+h_2,x+h_1+h_2\in A,\ \partial_{h_1,h_2}f(x)=0\big)\geq\delta.
    \end{equation*}
    Then, there is a set $A'\subseteq A$, $|A'|\geq\delta^{O(1)}|G|$, and an affine-linear map $\tilde{f}:G\to\mathbf{F}_p^m$ such that $f(x)=\tilde{f}(x)$ for all $x\in A'$.
\end{proposition}
It is routine to derive the above statement from Proposition~\ref{PFR} (1).

Now we can finish the proof. For $t \in G$, define $H_2(t) \subseteq H_1(t)$ to be the set of $(a,b)$ such that $(a,b,t) \in \Omega''$. Since $\Omega''$ is invariant, so is each $H_2(t)$: that is, if $(a,b) \in H_2(t)$ then $(a,b)^{\sigma} \in H_2(t)$ for all $\sigma \in S_3$. Fix some $t$ such that $|H_2(t)| \gg \delta^{O(1)}p^{-O(r)}|G|^2$, and write $H_2$ for $H_2(t)$ in what follows. It follows from Lemmas \ref{71lem} and \ref{lem72-a} that, if $(a,b) \in H_2$, we have
\begin{equation} \label{jabt} J(a,b) - J(a,t) \in \Spn{V_0}{V_0}. \end{equation} 
Define
\[ A_0 := \{a \in A : (a,b) \in H_2 \; \mbox{for some $b$}\}. \] For $a \in A_0$, define 
\[ F(a) := J(a,t).\] We claim that if $(a,b) \in H_2$, then all three of $a,b,c$ lie in $A_0$, and so $F(a)$, $F(b)$ and $F(c)$, where $c = -a - b$, are all defined. This follows from the invariance of $H_2(t)$: since $(a,b)^{\sigma}$ takes the values $(b,c)$ and $(c, a)$ for suitable $\sigma$, the result follows.

For each $(a,b) \in H_2$ we certainly have $(a,b) \in H$, and so from \eqref{cxy-jxy} it follows that \[ (\cob{1}M)(a,b) - J(a, b) \in \Spn{U_b}{U_c}.\]
Therefore, using \eqref{jabt},
\[ (\cob{1}M)(a,b) - F(a) \in \Spn{U_b}{U_c} + \Spn{V_0}{V_0}.\]
Since $F(b) \in U_b \otimes U_b$ and $F(c) \in U_c \otimes U_c$, we have 
\begin{align*}  (M - F)(a) + (M - F)(b) + (M - F)(c) & \in \Spn{U_b}{U_c} + \Spn{V_0}{V_0} \\ & = \Spn{U_b + V_0}{U_{-a-b} + V_0} . \end{align*}
Now we use the permutation invariance of the left-hand side to conclude that
\[  (M - F)(a) + (M - F)(b) + (M - F)(c) \in \bigcap_{(x,y) = (a,b)^{\sigma}}\Spn{U_x + V_0}{U_{-x-y} + V_0} \] That is, writing $X_x := U_x + V_0$, we have
\begin{equation}\label{six-inclusions}  (M - F)(a) + (M - F)(b) + (M - F)(c)  \in \Spn{X_x}{X_y}\end{equation} for all $(x,y)=(a,b)^{\sigma}$, $\sigma\in S_3$, and for all $(a,b) \in H_2$.

We now apply six further successive instances of Proposition \ref{prop:subspaces-tech}, followed by passing to an invariant closure, to locate a subspace $V_1 \le G$ with $\dim V_1 \ll r + \log(2/\delta)$ and an invariant set $H_3 \subseteq H_2$, $|H_3| \gg \delta^{O(1)} p^{-O(r)} |G|^2$, such that $X_x \cap X_y \le V_1$ for all $(x,y) = (a,b)^{\sigma}$, $(a,b) \in H_3$.
The mode of argument here is precisely analogous to the proof of Lemma \ref{lem72-a} and we omit the full details. If $(a,b) \in H_3$, then writing $c = -a - b$, we have
\begin{align*} \Spn{V_1}{V_1} & \supseteq \Spn{V_1}{X_b \cap X_c} \\
&= \Spn{V_1}{X_b} \cap \Spn{V_1}{X_c}\\
& \supseteq \Spn{X_a \cap X_c}{X_b} \cap \Spn{X_a \cap X_b}{X_c} \\ & = \Spn{X_a}{X_b}  \cap \Spn{X_c}{X_b} \cap \Spn{X_a}{X_c}\cap \Spn{X_b}{X_c}.\end{align*}
Thus, by \eqref{six-inclusions}, we conclude that if $(a,b) \in H_3$ then 
\[  (M - F)(a) + (M - F)(b) + (M - F)(c)  \in \Spn{V_1}{V_1}.\] 
Write $\pi : G \to G/V_1$ for the natural projection. Then the above gives that 
\[ 
(\pi\otimes\pi)(M - F)(a) + (\pi\otimes\pi)(M - F)(b) + (\pi\otimes\pi)(M - F)(c) = 0
\] 
for all $(a,b) \in H_3$, where $c = -a - b$.

By two applications of the Cauchy--Schwarz inequality followed by PFR in the form of Proposition~\ref{prop:approxpoly} (and since $H_3 \subset A_0 \times A_0 \subseteq G^2$), there is a set $A' \subseteq  A_0\subseteq A$, $|A'| \gg \delta^{O(1)} p^{-O(r)} |G|$, and an affine linear map $\phi : G \rightarrow \Mat_n(\F_p)/\Spn{V_1}{V_1}$ such that $(\pi\otimes\pi)(M - F)(x) = \phi(x)$ for all $x \in A'$. Let $\tilde \phi : G \rightarrow \Mat_n(\F_p)$ be an arbitrary affine linear lifting of $\phi$. Then for $x \in A'$ we have
\[ M(x) - F(x) - \tilde \phi(x) \in \Spn{V_1}{V_1}.\]
In particular, since $F(x) \in U_x \otimes U_x$,  
\[ 
\rk(M(x) - \tilde \phi(x)) \ll r + \log(2/\delta)
\] 
for $x \in A'$. This is the desired conclusion of Proposition \ref{rank-cohomo}.

\appendix

\section{Entropy}\label{ent-app}

For a more comprehensive discussion of the notions mentioned here, see the appendices of \cite{GGMT-f2,GGMT-fp}. In this paper we work with random variables taking values in some finite abelian group $G$. For the most part, $G$ can be arbitrary, but Theorem \ref{main-entropy} requires $G$ to be a vector space over $\F_p$. 

If $X$ is a $G$-valued random variable then we define its \emph{entropy} $\ent{X}$ by the formula
\[ \ent{X} \coloneqq \sum_{x \in G} p_X(x) \log \frac{1}{p_X(x)}\]
where $p_X(x) \coloneqq \P(X=x)$ is the probability mass function of $X$, with $\log$ denoting the logarithm to base $p$, and with the usual convention $0 \log \tfrac{1}{0} = 0$. We note that taking logs to base $p$ is unconventional, but convenient for this paper.

With this normalisation, if $W \le \F_p^n$ is a subspace and $U_W$ is uniform on $W$, then
\begin{equation}\label{uniform} \ent{U_W} = \dim W.\end{equation}

The \emph{entropic Ruzsa distance} $\dist{X}{Y}$ between two $G$-valued random variables $X, Y$ is defined by the formula
\begin{equation}\label{ruzsa-def}
 \dist{X}{Y} \coloneqq \ent{\tilde X - \tilde Y} - \tfrac{1}{2} \ent{\tilde X} - \tfrac{1}{2} \ent{\tilde Y},
\end{equation}
where $\tilde X, \tilde Y$ are independent copies of $X,Y$ respectively. We have
\begin{equation}\label{diff-h}
|\ent{X} - \ent{Y}| \le 2 \dist{X}{Y}.
\end{equation}
We define the \emph{mutual information} $\I(X:Y)$ by the formula
\begin{equation}\label{mutual-information-def}  \I(X:Y) \coloneqq \ent{X} + \ent{Y} - \ent{X, Y}. \end{equation}
The \emph{conditional entropy} $\ent{X \mid Y}$ of $X$ relative to $Y$ is given by the formula
\[  \ent{X \mid Y} \coloneqq \sum_y p_Y(y) \ent{X \mid Y = y}, \]
where $y$ ranges over the support of $p_Y$, and $(X \mid Y = y)$ denotes the random variable $X$ conditioned to $Y\mathop{=}y$; we observe the chain rule
\[
  \ent{X,Y} = \ent{X \mid Y} + \ent{Y}.
\]
Note
\[ \I(X : Y) = \ent{X} - \ent{X \mid Y},\]
so we have 
\[ 0 \le \I(X: Y) \le \ent{X}.\]

The following is the Polynomial Freiman--Ruzsa theorem over $\F_p$, which is \cite[Theorem 1.8]{GGMT-f2} for $p = 2$ and \cite[Theorem 1.3]{GGMT-fp} for odd $p$.
\begin{theorem}\label{main-entropy} Let $V$ be a vector space over $\F_p$ and suppose that $X, Y$ are $V$-valued random variables. Then there exists a subspace $H \leq V$ such that \[ \dist{X}{U_H}, \dist{Y}{U_H} \ll p^3 \dist{X}{Y}.\] 
\end{theorem}
The next result is the so-called entropic Balog--Szemer\'edi--Gowers theorem, as stated in \cite[Lemma A.2]{GGMT-f2}. (Note that, although that paper mainly works in characteristic 2, the relevant part of Appendix A works in any additive group.)
\begin{theorem}\label{ent-bsg-thm} Let $X, Y$ be $G$-valued random variables. Then,
\[
  \sum_z p_{X+Y}(z) \dist{X \mid X+Y=z}{Y \mid X+Y=z} \leq 3 \I(X : Y) + 2\ent{X + Y} - \ent{X} - \ent{Y}.
\]
\end{theorem}

We need a basic fact about the behaviour of entropy under group homomorphism.
\begin{lemma}\label{ent-group-homs}
Let $X$ be a $G$-valued random variable, and let $H$ be a finite subgroup of $G$. Denote by $\pi : G \rightarrow G/H$ the quotient map. Let $U_H$ be a uniform random variable on $H$. Then $\ent{\pi(X)} \le 2 \dist{X}{U_H}$.
\end{lemma}
\begin{proof} This is immediate from the fact that group homomorphisms contract Ruzsa distance \cite[Proposition 1.4]{GreenMannersTao2025}; indeed, $\dist{X}{U_H} \ge \dist{\pi(X)}{0} = \frac{1}{2}\ent{\pi(X)}$.
\end{proof}

\section{Basic properties of Span}
\label{span-appendix}

Recall the definition \eqref{spn-def} of $\Spn{V}{W}$ for two subspaces $V,W\leq G$,
\begin{equation*}
\Spn{V}{W} = V \otimes G + G \otimes W.    
\end{equation*}
We will require the following lemma giving equivalent conditions for a matrix to lie in this space.
\begin{lemma}\label{lem:stray}
  Let $V,W\leq G$. For all $M\in\Mat_n(\mathbf{F}_p)$, the following statements are equivalent:
  \begin{enumerate}
  \item[\textup{(1)}] $M\in \Spn{V}{W}$,
  \item[\textup{(2)}] for all $x\in V^\perp$, $M^Tx$ lies in $W$,
  \item[\textup{(3)}] $x^TMy=0$ for all $(x,y)\in V^\perp\times W^\perp$.
  \end{enumerate}
\end{lemma}
\begin{proof}
The key observations are that if $M \in V \otimes G$ then its columns lie in $V$ and so $M^T x = 0$ for $x \in V^{\perp}$. If $M \in G \otimes W$ then $\im M^T \subseteq W$.

(1) $\Rightarrow$ (2) is then immediate by linearity.

(2) $\Rightarrow$ (3). If $x \in V^{\perp}$ then $M^T x \in W$ and so if $y \in W^{\perp}$ then $x^T My = (M^T x)^T y = 0$.

(3) $\Rightarrow$ (1). Let $V',W'\leq G$ be complementary subspaces to $V, W$ respectively. Then
  \begin{align*}
    \Mat_n(\mathbf{F}_p)=G\otimes G&=(V\otimes W ) +  (V'\otimes W) +  (V\otimes W') +  (V'\otimes W') \\
    &=\big( (V\otimes G)+(G\otimes W) \big) + (V'\otimes W').
  \end{align*}
Given $M$ as in (3), write $M=M_1+M_2$ where $M_1\in  \Spn{V}{W} = V\otimes G+G\otimes W$ and
  $M_2\in V'\otimes W'$. Then, $x^TM_2y=0$ for all
  $(x,y)\in V^\perp\times W^\perp$ as well. Thus, for fixed $y \in W^{\perp}$ we have $M_2 y \in (V^{\perp})^{\perp} = V$. However the columns of $M_2$ lie in $V'$ and so $M_2 y \in V'$, and so $M_2 y \in V \cap V' = \{0\}$. Thus, $M_2 y = 0$ for all $y \in W^{\perp}$, which means that every row of $M_2$ lies in $(W^{\perp})^{\perp} = W$. But every row of $M_2$ lies in $W'$, and $W \cap W' = \{0\}$, and so $M_2$ is in fact zero.\end{proof}

Often throughout the paper, we will use simple linear-algebraic statements about $\Spn{V}{W}$, particularly
\begin{equation}\label{spn-lemma-1} \Spn{V \cap V'}{W} = \Spn{V}{W} \cap \Spn{V'}{W},  \end{equation} 
\begin{equation}\label{spn-lemma-2}   \Spn{A + B}{C} \cap \Spn{B}{A + C} = (A \otimes A) + \Spn{B}{C},\end{equation}
and
\begin{equation}\label{spn-lemma-3}  (U \otimes U) \cap \Spn{V}{W} \subseteq \Spn{U \cap V}{U \cap W}.\end{equation}

For~\eqref{spn-lemma-1}, the inclusion of the left-hand side in the right-hand side is obvious, and the inclusion of the right-hand side in the left-hand side follows immediately from the equivalence of (1) and (2) in Lemma~\ref{lem:stray} along with the fact that $(V\cap V')^\perp=V^\perp+V'^\perp$. For~\eqref{spn-lemma-2}, the inclusion of the right-hand side in the left-hand side is obvious, and the reverse inclusion follows from writing the left-hand side as
\begin{equation*}
    (A\otimes G+\Spn{B}{C})\cap(G\otimes A+\Spn{B}{C})
\end{equation*}
and then quotienting $\Mat_n(\mathbf{F}_p)$ by $\Spn{B}{C}$ while noting that the quotient space is naturally identified with $(G/B)\otimes (G/C)$, so that the quotient map is a tensor product of the quotient maps to $G/B$ and to $G/C$. For~\eqref{spn-lemma-3}, the inclusion again follows immediately from the equivalences of (1) and (2) in Lemma~\ref{lem:stray}.

\section{Symmetrisation}\label{sec:sym}

In this appendix we prove Lemma \ref{lem:symmetrization}. We recall the statement now. 

\begin{sym-lem-rpt}
 Let $\delta \in (0,1)$. Suppose that $f:G\to\mathbf{C}$ is $1$-bounded. Suppose that there exists a trilinear form $T:G^3\to\mathbf{F}_p$ for which
  \begin{equation*}
    \big|\E_{x,h_1,h_2,h_3\in G}\Delta_{h_1,h_2,h_3}f(x)e_p(T(h_1,h_2,h_3))\big|\geq\delta.
  \end{equation*}
  Then, there exists a polynomial $P :G\to\R/\Z$ of degree at most $3$ such that
  \begin{equation*}
    |\E_{x\in G}f(x)e(P(x))|\gg\delta^{O(1)}.
  \end{equation*}
\end{sym-lem-rpt}
For $p \ge 5$ the required result with polynomial bounds can be found in~\cite[Lemma~3.9]{Peluse2026}, but our proof below contains this case. We will rely on Theorem \ref{thm:rank} below\footnote{See \cite[Theorem 1.2]{Lampert2025} for a statement of this result that explicitly holds in all finite fields.}, which says that the partition rank of a $3$-tensor is bounded by a constant multiple of its analytic rank~\cite{AdiprasitoKazhdanZiegler2021,CohenMoshkovitz2022,Lampert2025}. We first recall the notions of analytic and partition rank, specialised to $3$-tensors.
\begin{definition}
Let $T : G^3 \rightarrow \F_p$ be a trilinear form. Its \textit{analytic rank} is
\[ \arank(T) := - \log_p \E_{x,y,z\in G}e_p(T(x,y,z))\] and its \textit{partition rank} $\prank(T)$ is the least $r$ for which there exist linear forms $L_i,L_j',L_k'':G\to\mathbf{F}_p$ and bilinear forms $B_i,B_j',B_k'':G^2\to\mathbf{F}_p$ such that
\begin{equation*}
T(x,y,z)=\sum_{i=1}^{r_1}L_i(x)B_i(y,z)+\sum_{j=1}^{r_2}L_j'(y)B_j'(x,z)+\sum_{k=1}^{r_3}L_k''(z)B_k''(x,y)
    \end{equation*}
    with $r_1 + r_2 + r_3 \le r$.
\end{definition}
See Tidor~\cite[Section 2]{Tidor2022} for more details.

\begin{theorem}\label{thm:rank}
Let $T : G^3 \rightarrow \F_p$ be a trilinear form. Then $\prank(T) \ll \arank(T)$.
\end{theorem}
\begin{remark}The implied constant is independent of the characteristic $p$.
\end{remark}

Lemma \ref{lem:symmetrization} could be proven by inserting Theorem \ref{thm:rank} into an argument of Tidor~\cite{Tidor2022}. We will give a quicker way to the result, though of course still relying on the key arguments of Tidor's work, via the following statement.

\begin{proposition}\label{prop:tidor}
    Let $\gamma\in(0,1)$ and $T:G^3\to\mathbf{F}_p$ be a trilinear form such that
    \begin{equation*}
        |\E_{x,y,z\in G}f_1(x)f_2(y)f_3(z)f_4(x+y)f_5(x+z)f_6(y+z)f_7(x+y+z)e_p(T(x,y,z))|\geq\gamma
    \end{equation*}
    for some $1$-bounded functions $f_1,\dots,f_7:G\to\mathbf{C}$. Then, there exists a subspace $V\leq G$ with $\codim V\ll_p \log(2/\gamma)$ and a polynomial $P:G\to\R/\Z$ of degree at most $3$ such that
    \begin{equation*}
        \frac{1}{p}T(h_1,h_2,h_3)=\partial_{h_1,h_2,h_3}P(x)
    \end{equation*}
    for all $h_1,h_2,h_3\in V$ and $x\in G$.
\end{proposition}
\begin{proof}
By \cite[Corollary 4.2]{Tidor2022}, it follows that $\arank(T - T_{\pi}) \ll \log(2/\gamma)$ for all $\pi \in S_3$. By Theorem \ref{thm:rank}, it follows that $\prank(T - T_{\pi}) \ll \log(2/\gamma)$ as well. From \cite[Proposition 4.3]{Tidor2022}, there is thus a subspace $V$ of codimension $\ll \log(2/\gamma)$ such that $T|_V = S|_V$, where $S$ is a symmetric trilinear form. 

The condition on a symmetric tensor $S$ in order for $\frac{1}{p} S$ to equal $\partial_{h_1, h_2,h_3}P$ for some polynomial $P:G\to\mathbf{R}/\mathbf{Z}$ of degree at most $3$ is discussed in \cite[Proposition 3.5]{Tidor2022}. Tidor calls this condition nCSM. When $p \ge 3$ there is no extra condition beyond symmetry, and so Proposition \ref{prop:tidor} holds.

In characteristic 2, the condition needed to be nCSM is that $S(x,x,y) = S(x,y,y)$. If $T = S$, the required statement would follow (after passing to a subspace of codimension $\ll \log(2/\gamma)$) immediately from the hypothesis of Proposition \ref{prop:tidor} and \cite[Proposition 4.6]{Tidor2022}. In our situation we only have $T|_V = S|_V$, but this is easily dealt with by foliating into cosets of $V$ and applying \cite[Lemma 4.7]{Tidor2022} to remove all lower-order terms coming from this operation. \end{proof}

With Proposition~\ref{prop:tidor} in hand, we can now give a short proof of Lemma~\ref{lem:symmetrization}, following the argument in~\cite[Lemma 3.9]{Peluse2026}.

\begin{proof}[Proof of Lemma~\ref{lem:symmetrization}]
    The first thing to note is that, by the pigeonhole principle, there exists $z\in G$ for which
    \begin{equation}\label{first25-avg}
        \Big|\E_{h_1,h_2,h_3\in G}\prod_{\omega\in\{0,1\}^3}\mathcal{C}^{|\omega|}f(z+\omega\cdot(h_1,h_2,h_3)) e_p(T(h_1,h_2,h_3))\Big|\geq \delta,
    \end{equation}
    where $\mathcal{C}$ denotes the complex conjugation operator and $|\omega|$ denotes the number of $1$'s appearing in $\omega$. Thus, since $f$ is $1$-bounded, the hypothesis of Proposition~\ref{prop:tidor} holds by taking $f_1(h_1)=f(z)\overline{f}(z+h_1)$, $f_2(h_2)=\overline{f}(z+h_2)$, $f_3(h_3)=\overline{f}(z+h_3)$, $f_4(h_1+h_2)=f(z+h_1+h_2)$, $f_5(h_1+h_3)=f(z+h_1+h_3)$, $f_6(h_2+h_3)=f(z+h_2+h_3)$, and $f_7(h_1+h_2+h_3)=\overline{f}(z+h_1+h_2+h_3)$. From the conclusion of that result, there exists a subspace $V\leq G$ of codimension $\ll \log(2/\delta)$ and a polynomial $P:G\to\R/\Z$ of degree at most $3$ such that
    \begin{equation}\label{t-phi} \frac{1}{p}T(h_1,h_2,h_3)=\partial_{h_1,h_2,h_3}P(x)\end{equation} for all $h_1,h_2,h_3\in V$ and $x\in G$.

    Splitting the average in the hypothesis of Lemma \ref{lem:symmetrization} into an average over triples of cosets of $V$ and applying the pigeonhole principle, we see that there is a triple $(a+V,b+V,c+V)$, which we now fix, such that
    \begin{equation*}
     \Big|\E_{x\in G}\E_{h_1,h_2,h_3\in V}\Delta_{a+h_1,b+h_2,c+h_3}f(x)e_p(T(a+h_1,b+h_2,c+h_3))\Big|\geq\delta.
    \end{equation*}
Denote by $\mathscr{B}$ the space of all functions $F : V^3 \rightarrow \R/\Z$ of variables $(h_1,h_2,h_3)$ that can be written as a sum $F_1(h_2,h_3) + F_2(h_1,h_3) + F_3(h_1,h_2)$. It is easy to see using the trilinearity of $T$ that 
    \begin{equation*}
        \frac{1}{p}T(a+h_1,b+h_2,c+h_3) - \frac{1}{p}T(h_1,h_2,h_3) \in \mathscr{B}.
    \end{equation*}
    Similarly, since $P$ has degree at most 3, $\partial_{h_1,h_2,h_3}P(x)$ is independent of $x$ and trilinear\footnote{In the first variable (for example) this follows from the cocycle identity $\partial_{h_1 + h'_1}P(x) = \partial_{h_1}P(x) + \partial_{h'_1}P(x + h_1)$, and then taking the $\partial_{h_2}\partial_{h_3}$ derivative of both sides; since third derivatives are independent of the base point, we obtain $\partial_{h_1 + h'_1,h_2,h_3}P(x) = \partial_{h_1,h_2,h_3}P(x) + \partial_{h'_1,h_2,h_3}P(x)$.} in $(h_1,h_2,h_3)$, it follows that
    \begin{equation*}
        \partial_{a+h_1,b+h_2,c+h_3}P(x) - \partial_{h_1,h_2,h_3}P(x) \in \mathscr{B}
    \end{equation*} for all $x \in G$.
     From \eqref{t-phi}, we therefore have
    \begin{equation*}
        \frac{1}{p} T(a+h_1,b+h_2,c+h_3) - \partial_{a+h_1,b+h_2,c+h_3}P(x) \in \mathscr{B}
    \end{equation*}
    for all $x\in G$. Thus, setting $\tilde{f}(x):=f(x)e(P(x))$, we have that
    \begin{equation*}
        \Big|\E_{x,h_1,h_2,h_3\in G}\Delta_{a+h_1,b+h_2,c+h_3}\tilde{f}(x)g_1(h_2,h_3)g_2(h_1,h_3)g_3(h_1,h_2)\Big|\geq p^{-3\codim{V}}\delta
    \end{equation*}
    for some $1$-bounded functions $g_1,g_2,g_3:G^2\to\mathbf{C}$ (where we have absorbed the indicator functions $1_V(h_1)$, $1_V(h_2)$, and $1_V(h_3)$ into the $g_i$'s). By three applications of the Cauchy--Schwarz inequality to eliminate $g_1, g_2, g_3$ successively, it follows that $\|\tilde{f}\|_{U^3}\gg \delta^{O(1)}$. Applying the inverse theorem for the $U^3$-norm (Theorem~\ref{thm:U3}) completes the proof of the lemma.
\end{proof}

\bibliographystyle{amsplain0}
\bibliography{main.bib}

\end{document}